\documentclass[11pt,reqno]{amsart}

\usepackage[a4paper,margin=1.05in]{geometry}
\usepackage{amsmath,amssymb,amsthm,mathtools}
\usepackage{microtype}
\usepackage{cite}
\usepackage{xcolor}
\usepackage[colorlinks=true,linkcolor=blue!60!black,citecolor=blue!60!black,urlcolor=blue!60!black]{hyperref}

\AtBeginDocument{%
  \setlength{\abovedisplayskip}{11pt plus 3pt minus 2pt}%
  \setlength{\belowdisplayskip}{11pt plus 3pt minus 2pt}%
  \setlength{\abovedisplayshortskip}{8pt plus 2pt minus 2pt}%
  \setlength{\belowdisplayshortskip}{8pt plus 2pt minus 2pt}%
}
\allowdisplaybreaks[2]

\numberwithin{equation}{section}

\newtheoremstyle{spacious}%
  {12pt plus 3pt minus 2pt}
  {12pt plus 3pt minus 2pt}
  {\itshape}
  {}
  {\bfseries}
  {.}
  {.6em}
  {}

\newtheoremstyle{spaciousremark}%
  {10pt plus 2pt minus 2pt}
  {10pt plus 2pt minus 2pt}
  {\normalfont}
  {}
  {\itshape}
  {.}
  {.6em}
  {}

\theoremstyle{spacious}
\newtheorem{theorem}{Theorem}[section]
\newtheorem{proposition}[theorem]{Proposition}
\newtheorem{lemma}[theorem]{Lemma}
\newtheorem{corollary}[theorem]{Corollary}
\newtheorem{question}{Question}[section]

\theoremstyle{spaciousremark}
\newtheorem{remark}[theorem]{Remark}

\begin{document}
\title[Logarithmic Carleson Embeddings for $Q_K$ Spaces]{Logarithmic Carleson Embeddings for $Q_K$ Spaces}

\author[Wujun Cao, Songxiao Li and Bin Liu]{Wujun Cao, Songxiao Li and Bin Liu$^{*}$}
\thanks{$^{*}$Corresponding author: Bin Liu
  (\href{mailto:liubin_taixi@163.com}{\texttt{liubin\_taixi@163.com}}).}
\address{Wujun Cao: Department of Mathematics, Shantou University, 515063, Shantou, Guangdong, P.R. China.}
\email{24wjcao@stu.edu.cn}

\address{Songxiao Li: Department of Mathematics, Shantou University, 515063, Shantou, Guangdong, P.R. China.}
\email{jyulsx@163.com}

\address{Bin Liu: School of Mathematical Sciences, Chengdu University of Technology, 610059, Chengdu, Sichuan, P.R.China.}
\email{liubin\_taixi@163.com}


\begin{abstract}
Let \(K\) be an admissible weight for the Möbius invariant space \(Q_K\) on the unit disk \(\mathbb D\), and set $
\phi_K(s)=\sup_{0<t\leq1}\frac{K(st)}{K(t)}.
$
We investigate the boundedness and compactness of the canonical embedding \(J_\mu:Q_K\to T_K^\infty(\mu)\), where \(T_K^\infty(\mu)\) is the   \(K\) tent space associated with a positive Borel measure \(\mu\). Under the condition

$$
\frac{\phi_K(s)}{K(s)}
\lesssim \left(\log\frac es\right)^{\theta},
\qquad 0<s\leq1,
$$
for some \(0\leq\theta<1\), we show that \(J_\mu\) is bounded if and only if  $
\sup_{I\subset\mathbb T}\Lambda_{K,\mu}(I)<\infty,
$
where
$$
\Lambda_{K,\mu}(I)=
\left(\log\frac2{|I|}\right)^2
\int_{S(I)}
\frac{K((1-|z|)/|I|)}{K(1-|z|)}
\,d\mu(z).
$$
Moreover, \(J_\mu\) is compact if and only if \(J_\mu\) is bounded and \(\Lambda_{K,\mu}(I)\to0\) as \(|I|\to0\). These results extend Xiao's logarithmic Carleson embedding theorem for \(Q_p\) spaces. Both characterizations fail at \(\theta=1\) for the weight \(K_*(t)=t^{1/2}/\log(e/t)\), \(0<t\le1\).
We also construct an admissible weight \(K\) with
\(\phi_K(s)/K(s)=o(\log(e/s))\) as \(s\to0^+\) and a finite atomic measure
\(\mu\) for which \(\Lambda_{K,\mu}\) is bounded and tends to zero as
\(|I|\to0\), yet \(J_\mu\) is unbounded.
\end{abstract}

\maketitle

\section{Introduction}
\label{sec:intro}

Let $\mathbb{D}=\{z\in\mathbb{C}:|z|<1\}$ denote the open unit disk, $\mathbb{T}=\partial\mathbb{D}$ the unit circle, and $dA(z)=\frac{1}{\pi}\,dx\,dy$ the normalized Lebesgue area measure on $\mathbb{D}$. Let $H(\mathbb{D})$ be the space of all analytic functions on $\mathbb{D}$. For an arc $I\subset\mathbb{T}$ of normalized arc length $|I|\in(0,1]$, the associated Carleson box is
$
S(I)
=
\bigl\{r\zeta\in\mathbb{D}: 1-|I|\le r<1,\ \zeta\in I\bigr\},
$
with the convention $S(\mathbb{T})=\mathbb{D}$.

For $p\in(0,\infty)$, the classical M\"obius invariant space $Q_p$ consists of all $f\in H(\mathbb{D})$ such that
\[
\|f\|_{Q_p,*}^2
=
\sup_{a\in\mathbb{D}}
\int_{\mathbb{D}} |f'(z)|^2 \bigl(1-|\varphi_a(z)|^2\bigr)^p\,dA(z)
<\infty,
\]
where $\varphi_a(z)=(a-z)/(1-\overline{a}z)$ is the M\"obius automorphism of $\mathbb{D}$ interchanging $0$ and $a$ (see \cite{Xiao2001,Xiao2006}). In \cite{Xiao2008}, Xiao resolved the $Q_p$ Carleson measure problem for the tent space $T_p^\infty(\mu)$ equipped with the norm
\[
\|F\|_{T_p^\infty(\mu)}^2
=
\sup_{I\subset\mathbb{T}}
\frac{1}{|I|^p}
\int_{S(I)} |F(z)|^2\,d\mu(z).
\]
Specifically, he proved that for any positive Borel measure $\mu$ on $\mathbb{D}$, the identity embedding $J_\mu:Q_p\to T_p^\infty(\mu)$ is bounded if and only if
\begin{equation}
\label{eq:intro-xiao}
\sup_{I\subset\mathbb{T}}
\left(\log\frac{2}{|I|}\right)^2
\frac{\mu(S(I))}{|I|^p}
<\infty,
\end{equation}
and compact if and only if \eqref{eq:intro-xiao} holds and
\[
\lim_{|I|\to 0}
\left(\log\frac{2}{|I|}\right)^2
\frac{\mu(S(I))}{|I|^p}
=0.
\]

For a nondecreasing right continuous function $K:[0,\infty)\to[0,\infty)$, the M\"obius invariant space $Q_K$ consists of all $f\in H(\mathbb{D})$ such that
\[
\|f\|_{Q_K,*}^2
=
\sup_{a\in\mathbb{D}}
\int_{\mathbb{D}} |f'(z)|^2 K\bigl(g(z,a)\bigr)\,dA(z)
<\infty,
\]
where $g(z,a)=\log(1/|\varphi_a(z)|)$ is the Green function of $\mathbb{D}$ with logarithmic pole at $a$ (see \cite{EssenWulan2002,EssenWulanXiao2006,WulanZhu2017}). We equip $Q_K$ with the norm
$
\|f\|_{Q_K}=|f(0)|+\|f\|_{Q_K,*}.
$   Under some mild assumptions recalled in Section~\ref{sec:prelim}, we see that 
\begin{equation}
\label{eq:intro-QK-box}
\|f\|_{Q_K,*}^2
\asymp
\sup_{I\subset\mathbb{T}}
\int_{S(I)} |f'(z)|^2
K\!\left(\frac{1-|z|}{|I|}\right)dA(z).
\end{equation}

Motivated by \eqref{eq:intro-QK-box}, for any positive Borel measure $\mu$ on $\mathbb{D}$ we define the   $K$ tent space $T_K^\infty(\mu)$ as the space of $\mu$ measurable functions $F$  for which
\begin{equation}
\label{eq:intro-TK-norm}
\|F\|_{T_K^\infty(\mu)}^2
=
\sup_{I\subset\mathbb{T}}
\int_{S(I)} |F(z)|^2
\frac{K\bigl((1-|z|)/|I|\bigr)}{K(1-|z|)}\,d\mu(z)
<\infty.
\end{equation}
When $K(t)=t^p$, the weight ratio simplifies to
\[
\frac{K\bigl((1-|z|)/|I|\bigr)}{K(1-|z|)}
=
\frac{1}{|I|^p},
\]
so $T_K^\infty(\mu)$ reduces directly to Xiao's tent space $T_p^\infty(\mu)$. Throughout this paper, we denote by $J_\mu$ the canonical
embedding
\[
J_\mu:Q_K\to T_K^\infty(\mu),\qquad J_\mu f=f.
\]

In \cite{Xiao2008}, Xiao studied embeddings of \(Q_p\) spaces. This naturally raises the question of whether a corresponding single box logarithmic condition also characterizes the boundedness of \(J_\mu\colon Q_K\to T_K^\infty(\mu)\). Recent developments on closely related questions include: (i) dyadic capacity criteria for differentiation operators on \(Q_K\) \cite{HuLuoXiaoZhou2026}; (ii) embedding theorems from Bloch and \(Q_p\) spaces into Lebesgue spaces \cite{HuZhou2026}; and (iii) boundedness results concerning the embedding \(Q_K\to L^2(\mu)\), Volterra type operators, and pointwise multipliers on \(Q_K\) \cite{CaoJiangLi2026}. In contrast, \cite{HuXiaoZhou2026} investigates \(J_\mu\) with a different tent space target, namely \(T_{p,2}^2(\mu)\); this work refutes the Liu--Lou--Zhu conjecture and establishes a capacity based boundedness criterion. Among these, \cite{CaoJiangLi2026} already provides general non-testing conditions for such operator problems and constructs counterexamples to the logarithmic multiplier conjecture for a class of weights.

The goal of the present work is different. We seek to isolate a structural range of weights for which the single box logarithmic test is sufficient, and to show that this test breaks down at the critical logarithmic growth rate. In particular, we show that the corresponding compactness criterion may fail even when the underlying embedding remains bounded. One important distinction from the power case $K(t)=t^p$ is that the term $K\bigl((1-|z|)/|I|\bigr)/K(1-|z|)$ in \eqref{eq:intro-TK-norm} depends jointly on $|I|$ and $1-|z|$. This observation motivates the central question studied in this paper.

\begin{question}
\label{q:main}
Under what structural conditions on an admissible weight $K$ are the boundedness and compactness of the embedding $J_\mu:Q_K\to T_K^\infty(\mu)$ characterized by the finiteness and (in addition to finiteness) vanishing, respectively, of
\[
\left(\log\frac{2}{|I|}\right)^2
\int_{S(I)}
\frac{K\bigl((1-|z|)/|I|\bigr)}{K(1-|z|)}\,d\mu(z)
\]
over arcs $I\subset\mathbb{T}$?
\end{question}

To answer Question~\ref{q:main}, recall the standard auxiliary function from \cite{EssenWulanXiao2006,WulanZhu2017}:
\begin{equation}
\label{eq:intro-phiK}
\phi_K(s)
=
\sup_{0<t\le 1}
\frac{K(st)}{K(t)},
\qquad s>0.
\end{equation}
Taking $t=1$ in \eqref{eq:intro-phiK} gives $K(1)\phi_K(s)/K(s)\ge 1$ on $(0,1]$, with equality $K(1)\phi_K(s)/K(s)\equiv 1$ for every power weight $K(t)=c\,t^p$ ($c,p>0$). Thus the normalized quotient $K(1)\phi_K(s)/K(s)$ provides a one-sided measure of the failure of the inequality $K(st)K(1)\le K(s)K(t)$ on $(0,1]^2$; it can also be identically one for non-power weights (see Proposition~\ref{prop:log-weights}). Our first main result gives a single-box logarithmic characterization whenever $\phi_K(s)/K(s)$ is bounded above by a constant multiple of $(\log(e/s))^\theta$ for some fixed $0\le\theta<1$.

\begin{theorem}
\label{thm:main-subcritical}
Let $K$ be an admissible weight, and suppose that there exists $0\le\theta<1$ such that
\begin{equation}
\label{eq:main-defect}
\frac{\phi_K(s)}{K(s)}
\lesssim
\left(\log\frac{e}{s}\right)^{\theta},
\qquad 0<s\le 1.
\end{equation}
Let $\mu$ be a positive Borel measure on $\mathbb{D}$. Then the following statements hold.
\begin{enumerate}
\item The embedding $J_\mu:Q_K\to T_K^\infty(\mu)$ is bounded if and only if
\begin{equation}
\label{eq:main-bounded}
\sup_{I\subset\mathbb{T}}
\left(\log\frac{2}{|I|}\right)^2
\int_{S(I)}
\frac{K\bigl((1-|z|)/|I|\bigr)}{K(1-|z|)}\,d\mu(z)
<\infty,
\end{equation}
in which case
\begin{equation}
\label{eq:main-norm-equiv}
\|J_\mu\|_{Q_K\to T_K^\infty(\mu)}^2
\asymp
\sup_{I\subset\mathbb{T}}
\left(\log\frac{2}{|I|}\right)^2
\int_{S(I)}
\frac{K\bigl((1-|z|)/|I|\bigr)}{K(1-|z|)}\,d\mu(z).
\end{equation}

\item The embedding $J_\mu:Q_K\to T_K^\infty(\mu)$ is compact if and only if \eqref{eq:main-bounded} holds and
\begin{equation}
\label{eq:main-compact}
\lim_{|I|\to 0}
\left(\log\frac{2}{|I|}\right)^2
\int_{S(I)}
\frac{K\bigl((1-|z|)/|I|\bigr)}{K(1-|z|)}\,d\mu(z)
=0.
\end{equation}
\end{enumerate}
\end{theorem}

Theorem~\ref{thm:main-subcritical} reduces to Xiao's theorem \cite{Xiao2008} in the special case $K(t)=t^p$, corresponding to $\theta=0$. It further generalizes to perturbations of the power law that incorporate logarithmic terms, for which the ratio $\phi_K(s)/K(s)$ becomes unbounded. As an application, this result supplies explicit single box testing conditions for the Volterra integral operator $V_g f(z)=\int_0^z f(\zeta)g'(\zeta)\,d\zeta$ and the pointwise multiplication operator $M_g f = g f$ acting on the space $Q_K$.

Our second main result shows that the strict inequality $\theta<1$ in \eqref{eq:main-defect} is sharp as a uniform sufficient condition for the boundedness and compactness of the embedding map. This statement does not assert that the condition \eqref{eq:main-defect} is necessary for every admissible weight.

\begin{theorem}
\label{thm:main-critical}
Define the function $K_* \colon [0,\infty) \to [0,\infty)$ by
\begin{equation}
\label{eq:intro-Kstar}
K_*(t)
=
\frac{t^{1/2}}{1+\log(1/t)},
\qquad 0<t\le 1,
\end{equation}
with the convention $K_*(0)=0$ and $K_*(t)=1$ whenever $t\ge 1$. Then $K_*$ is an admissible weight, and it satisfies
\begin{equation}
\label{eq:intro-Kstar-defect}
\frac{\phi_{K_*}(s)}{K_*(s)}
=
\log\frac{e}{s},
\qquad 0<s\le 1.
\end{equation}

Furthermore, there exist two finite positive Borel measures $\mu$ and $\nu$, both supported on the same countable subset of $\mathbb{D}$. For each measure $\lambda$ chosen from $\{\mu,\nu\}$, the estimates
\begin{equation}
\label{eq:intro-Kstar-test}
\sup_{I\subset\mathbb{T}}
\left(\log\frac{2}{|I|}\right)^2
\int_{S(I)}
\frac{K_*\bigl((1-|z|)/|I|\bigr)}{K_*(1-|z|)}\,d\lambda(z)
<\infty
\end{equation}
and
\begin{equation}
\label{eq:intro-Kstar-vanish}
\lim_{|I|\to 0}
\left(\log\frac{2}{|I|}\right)^2
\int_{S(I)}
\frac{K_*\bigl((1-|z|)/|I|\bigr)}{K_*(1-|z|)}\,d\lambda(z)
=0
\end{equation}
hold. The two embeddings behave differently:
\begin{enumerate}
\item the embedding $J_\mu \colon Q_{K_*} \to T_{K_*}^\infty(\mu)$ is unbounded;
\item the embedding $J_\nu \colon Q_{K_*} \to T_{K_*}^\infty(\nu)$ is bounded but noncompact.
\end{enumerate}
\end{theorem}
 
Every weight satisfying \eqref{eq:main-defect} also satisfies
$\phi_K(s)/K(s)=o(\log(e/s))$ as $s\to0^+$.
Corollary~\ref{cor:little-o} shows that this weaker condition does not suffice
for the boundedness characterization in Theorem~\ref{thm:main-subcritical}\textup{(i)}.
Even when both \eqref{eq:main-bounded} and \eqref{eq:main-compact} hold,
the embedding can be unbounded.

The role of the exponent $\theta<1$ can be seen on a dyadic tree. Fix an arc $I\subset\mathbb{T}$, and define
\[
d\sigma_I(z)
=
\mathbf{1}_{S(I)}(z)\,
\frac{K\bigl((1-|z|)/|I|\bigr)}{K(1-|z|)}\,d\mu(z).
\]
Under assumption \eqref{eq:main-defect}, we obtain the localized estimate on subtrees
\[
\sigma_I(S(J))
\lesssim
\left(
\sup_{H\subset\mathbb{T}}
\left(\log\frac{2}{|H|}\right)^2
\int_{S(H)}
\frac{K\bigl((1-|z|)/|H|\bigr)}{K(1-|z|)}\,d\mu(z)
\right)
\frac{K(|J|/|I|)}{\bigl(\log(2/|J|)\bigr)^{2-\theta}}
\]
for every dyadic subarc $J\subseteq I$. To combine a Whitney decomposition of $S(I)$ with a weighted Hardy inequality over dyadic trees, we require the exponent $\rho=2-\theta$ to satisfy $\rho>1$. This condition guarantees convergence of the sum $\sum_{r=0}^\infty (1+r)^{-\rho}$ along each chain of ancestors. When $\theta=1$, the resulting series is the divergent harmonic series. This divergence is exploited by Bergman projected Whitney functions supported on a separated $B$-adic Cantor tree to construct counterexamples showing that both characterizations cease to hold.

The paper is arranged as follows. In the next section, we give the definitions and elementary properties of the $Q_K$ spaces and the tent space $T_K^\infty(\mu)$ and state the key growth and compactness lemmas. Building on these results, we establish the necessity of the boundedness condition \eqref{eq:main-bounded} and the compactness condition \eqref{eq:main-compact} for all admissible functions $K$. We develop a weighted Hardy inequality on dyadic trees and prove Theorem~\ref{thm:main-subcritical} in Section~\ref{sec:subcritical}. Section~\ref{sec:applications} presents several applications of our embedding theorem for $Q_K$. As a special case, we recover Xiao's logarithmic Carleson embedding theorem for
$Q_p$. We then investigate logarithmic perturbations of power weights and characterize the boundedness and compactness of Volterra integral operators as well as the pointwise multipliers of $Q_K$ under condition~\eqref{eq:main-defect}. In Section~\ref{sec:critical}, we construct the counterexamples in Theorem~\ref{thm:main-critical} and Corollary~\ref{cor:little-o}.

Throughout, we write $A \lesssim B$ to mean $A \le C B$ for some absolute constant $C > 0$, and $A \asymp B$ when both $A \lesssim B$ and $B \lesssim A$ hold. Unless otherwise noted, constants appearing in embedding estimates may depend on the weight and its fixed structural parameters, but they are independent of the measure, the function, or the arc. An unbounded embedding means that no uniform constant exists for the corresponding embedding inequality.

\section{Preliminaries}
\label{sec:prelim}

Following \cite{EssenWulanXiao2006,WulanZhu2017}, and adopting the formulation given in \cite[Section 1]{HuLuoXiaoZhou2026}, we call a nondecreasing, right-continuous function $K:[0,\infty)\to[0,\infty)$ an admissible weight provided that it satisfies:
 \begin{enumerate}
    \item $K(0)=0$ and $K(t)>0$ for all $t>0$;
    \item $\int_{\mathbb{D}} K\bigl(\log\frac{1}{|z|}\bigr)\,dA(z)<\infty$;
    \item define $\phi_K(s)=\sup_{0<t\le 1}K(st)/K(t)$ for $s>0$. We require
    \begin{equation}
    \label{eq:admissible-phi}
    \int_0^1 \frac{\phi_K(s)}{s}\,ds<\infty
    \qquad\text{and}\qquad
    \int_1^\infty \frac{\phi_K(s)}{s^{1+\sigma}}\,ds<\infty
    \quad\text{for some }\sigma>0.
    \end{equation}
    \item $K$ satisfies the doubling condition
    \begin{equation}
    \label{eq:K-doubling}
    K(2t)\le C_K K(t),
    \qquad 0<t\le\frac{1}{2}.
    \end{equation}
\end{enumerate}

Set $t=1$ in the definition of $\phi_K$. For $0<s\le 1$, we obtain
\[
\phi_K(s)\ge\frac{K(s\cdot 1)}{K(1)}=\frac{K(s)}{K(1)}. \]
This implies $\frac{K(1)\phi_K(s)}{K(s)}\ge 1$ on the interval $(0,1]$.

By \cite[Theorem 2.18 and Theorem 4.8]{WulanZhu2017} (see also \cite{EssenWulanXiao2006} and the formulation under assumptions (a)--(d) in \cite[Section 1]{HuLuoXiaoZhou2026}), the admissibility conditions imposed above yield the following norm equivalences:
\begin{align}
\|f\|_{Q_K,*}^2
&\asymp
\sup_{a\in\mathbb{D}}
\int_{\mathbb{D}} |(f\circ\varphi_a)'(z)|^2 K(1-|z|^2)\,dA(z)
\nonumber\\
&\asymp
\sup_{I\subset\mathbb{T}}
\int_{S(I)} |f'(z)|^2
K\!\left(\frac{1-|z|}{|I|}\right)dA(z).
\label{eq:QK-equiv}
\end{align}

When working with the Green-function integral, the value of the integrand at the pole $z=a$ does not affect the integral. We verify the first equivalence in \eqref{eq:QK-equiv} by changing variables via $\varphi_a$ and setting $F=(f\circ\varphi_a)'$. For points satisfying $1/2\le |z|<1$, the quantities $\log(1/|z|)$ and $1-|z|^2$ are comparable. On the disk $|z|<1/2$, subharmonicity gives
\[
\sup_{|z|\le 1/2}|F(z)|^2
\lesssim\int_{|w|<3/4}|F(w)|^2\,dA(w)
\lesssim\int_{\mathbb D}|F(w)|^2K(1-|w|^2)\,dA(w).
\]
The integrability hypothesis on $K(\log(1/|z|))$ therefore bounds the contribution of the Green-function integral near the pole. The reverse estimate on $|z|<1/2$ follows from the inequalities $K(1-|z|^2)\le K(1)$ and $K(\log(1/|z|))\ge K(\log 2)>0$.  

It follows from \eqref{eq:admissible-phi} and the monotonicity of $\phi_K$ that $\phi_K(c)<\infty$ for every $c>0$. Consequently,
\[
K(s)\asymp K(t)
\qquad\text{whenever}\qquad
s\asymp t,\quad s,t\in(0,1].
\]
Moreover, since
\[
0<1-|z|\le \frac{1-|z|}{|I|}\le 1,
\qquad z\in S(I),
\]
it follows from \eqref{eq:intro-TK-norm} and \eqref{eq:QK-equiv} that any two admissible weights coinciding on $[0,1]$ induce equivalent norms on $Q_K$
and identical norms on $T_K^\infty(\mu)$.

For decompositions associated with arbitrary Borel measures, we adopt half open arcs. Under this convention, the full unit circle corresponds to a single root, and we set $S(\mathbb T)=\mathbb D$. Replacing half-open arcs with closed arcs does not affect conditions \eqref{eq:main-bounded} and \eqref{eq:main-compact}. Indeed, for any closed arc $I$, there exists a half open arc $I'$ or the full circle such that $I\subseteq I'$ and $|I|\le |I'|\le 2|I|$. By the definition and monotonicity of $\phi_K$, we have
\[
K\!\left(\frac{1-|z|}{|I|}\right)
\le \phi_K(2)
K\!\left(\frac{1-|z|}{|I'|}\right),
\qquad z\in S(I).
\]
The assertion follows from $S(I)\subseteq S(I')$ and
\[
\log\frac{2}{|I|}\asymp\log\frac{2}{|I'|}.
\]
The converse follows by taking the closure of each half open arc.

We define $T_K$ as the collection of all measurable functions $G$ on $\mathbb{D}$ for which
\[
\|G\|_{T_K}^2
=
\sup_{I\subset\mathbb{T}}
\int_{S(I)} |G(z)|^2
K\!\left(\frac{1-|z|}{|I|}\right)dA(z)
<\infty.
\]
In view of equivalence \eqref{eq:QK-equiv}, a function $f$ belongs to $Q_K$ precisely when its derivative $f'$ belongs to $T_K$, and the corresponding norms satisfy $\|f\|_{Q_K,*}\asymp\|f'\|_{T_K}$.

We state the standard Bloch embedding and pointwise growth estimates for $Q_K$ in the next lemma (see \cite[Corollary~2.10]{WulanZhu2017}).  

\begin{lemma}
\label{lem:QK-growth}
Let $K$ be an admissible weight. Then $Q_K$ embeds continuously into the Bloch space $\mathcal{B}$. In particular, for every $f\in Q_K$ and every $z\in\mathbb{D}$,
\begin{equation}
\label{eq:QK-Bloch-deriv}
|f'(z)|
\lesssim
\frac{\|f\|_{Q_K}}{1-|z|^2}
\end{equation}
and
\begin{equation}
\label{eq:QK-Bloch-point}
|f(z)|
\lesssim
\|f\|_{Q_K}\log\frac{2}{1-|z|}.
\end{equation}
\end{lemma}

Let $\mu$ be a nonnegative Borel measure on $\mathbb{D}$. The $K$ tent space $T_K^\infty(\mu)$, whose norm is given by \eqref{eq:intro-TK-norm}, satisfies
\begin{equation}
\label{eq:tent-L2}
\|F\|_{T_K^\infty(\mu)}^2
\ge
\int_{\mathbb{D}} |F(z)|^2\,d\mu(z).
\end{equation}
We identify functions that coincide $\mu$ almost everywhere. Under this identification, $T_K^\infty(\mu)$ forms a Banach space. Indeed, inequality \eqref{eq:tent-L2} guarantees that every Cauchy sequence in $T_K^\infty(\mu)$ is Cauchy in $L^2(\mu)$. Applying Fatou's lemma on each tent box and then taking the supremum over all such boxes yields convergence with respect to the tent space norm. We use the following standard sequential criterion for compactness of $J_\mu$, see \cite{Tjani1996}. We omit the detail of the proof.

\begin{lemma}
\label{lem:compact-criterion}
Let $K$ be an admissible weight and suppose that $J_\mu:Q_K\to T_K^\infty(\mu)$ is bounded. Then $J_\mu$ is compact if and only if
\[
\lim_{n\to\infty}\|J_\mu f_n\|_{T_K^\infty(\mu)}=0
\]
for every bounded sequence $\{f_n\}\subset Q_K$ that converges to $0$ uniformly on compact subsets of $\mathbb{D}$.
\end{lemma}

We now construct logarithmic test functions to verify the necessity of \eqref{eq:main-bounded} and \eqref{eq:main-compact}. For each $a\in\mathbb{D}$, define
\[
F_a(z)
=
\log\frac{8}{1-\overline{a}z},
\qquad z\in\mathbb{D},
\]
where the logarithm is taken on its principal branch. Given an arc $I\subset\mathbb{T}$ with midpoint $\zeta_I$, set $a_I=(1-|I|)\zeta_I$, and let
\[
G_I(z)
=
\frac{F_{a_I}(z)^2}{\log(2/|I|)},
\qquad z\in\mathbb{D}.
\]

\begin{lemma}
\label{lem:log-test}
Let $K$ be an admissible weight. The following statements hold:
\begin{enumerate}
\item $\sup_{a\in\mathbb{D}}\|F_a\|_{Q_K}<\infty$ and $\sup_{I\subset\mathbb{T}}\|G_I\|_{Q_K}<\infty$;
\item For every arc $I\subset\mathbb{T}$ and every $z\in S(I)$,
\begin{equation}
\label{eq:log-test-lower}
|F_{a_I}(z)|\ge\log\frac{2}{|I|}
\qquad\text{and}\qquad
|G_I(z)|\ge\log\frac{2}{|I|}.
\end{equation}
\item if $\{I_n\}$ is a sequence of arcs satisfying $|I_n|\to 0$, then $G_{I_n}$ converges uniformly to $0$ on every compact subset of $\mathbb{D}$.
\end{enumerate}
\end{lemma}

\begin{proof}
Since $F_a(0)=\log 8$, it is enough to control the seminorm $\|F_a\|_{Q_K,*}$. Fix an arc $I\subset\mathbb{T}$ and write $h=|I|$. The derivative is $F_a'(z)=\overline{a}/(1-\overline{a}z)$. Pass to polar coordinates $z=re^{i\theta}$, let $\rho=|a|$, and use the Poisson identity
\[
\int_0^{2\pi}\frac{d\theta}{|1-\rho r e^{i\theta}|^2}
=
\frac{2\pi}{1-\rho^2 r^2}
\lesssim
\frac{1}{(1-\rho)+(1-r)}.
\]
Substitute $t=1-r$ and $s=t/h$. We compute
\begin{align*}
\int_{S(I)} |F_a'(z)|^2 K\!\left(\frac{1-|z|}{h}\right)dA(z)
&\le
\frac{1}{\pi}\int_{1-h}^1 K\!\left(\frac{1-r}{h}\right)
\left(\int_0^{2\pi}\frac{d\theta}{|1-\rho r e^{i\theta}|^2}\right)r\,dr
\\
&\lesssim
\int_0^h \frac{K(t/h)}{(1-\rho)+t}\,dt \le \int_0^h \frac{K(t/h)}{t}\,dt
\\
&=
\int_0^1 \frac{K(s)}{s}\,ds \le
K(1)\int_0^1 \frac{\phi_K(s)}{s}\,ds
<\infty,
\end{align*}
where the finiteness follows from condition \eqref{eq:admissible-phi}. Taking the supremum over all arcs $I\subset\mathbb{T}$ and appealing to the equivalence \eqref{eq:QK-equiv} gives $\sup_{a\in\mathbb{D}}\|F_a\|_{Q_K}<\infty$.

Next, for all $a,z\in\mathbb{D}$,
\[
|F_a(z)|
\le
\log\frac{8}{1-|a|}+\frac{\pi}{2}
\lesssim
\log\frac{2}{1-|a|}.
\]
Set $a=a_I$. Then $\sup_{z\in\mathbb{D}}|F_{a_I}(z)|\lesssim\log(2/|I|)$. Differentiating $G_I$ and using the preceding estimate, we obtain
\[
|G_I'(z)|
=\frac{2|F_{a_I}(z)|}{\log(2/|I|)}|F_{a_I}'(z)|
\lesssim |F_{a_I}'(z)|.
\]
Since
\[
|G_I(0)|=\frac{(\log 8)^2}{\log(2/|I|)}
\le \frac{(\log 8)^2}{\log 2},
\]
it follows that
\[
\|G_I\|_{Q_K}
\lesssim 1+\|F_{a_I}\|_{Q_K,*}
\lesssim 1.
\]
This proves (i).

To prove (ii), let $z=r\zeta\in S(I)$ and write $h=|I|$.
Since $\zeta_I$ is the midpoint of $I$, we have
\[
1-r\le h
\qquad\text{and}\qquad
|1-\overline{\zeta_I}\zeta|\le\pi h.
\]
Hence,
\begin{align*}
|1-\overline{a_I}z|^2
&=\bigl(1-(1-h)r\bigr)^2
  +(1-h)r|1-\overline{\zeta_I}\zeta|^2
\\
&\le (4+\pi^2)h^2
\le 16h^2.
\end{align*}
Consequently,
\[
|F_{a_I}(z)|
\ge \operatorname{Re}F_{a_I}(z)
=\log\frac{8}{|1-\overline{a_I}z|}
\ge \log\frac{2}{|I|},
\]
and therefore
\[
|G_I(z)|
=\frac{|F_{a_I}(z)|^2}{\log(2/|I|)}
\ge \log\frac{2}{|I|}.
\]
This proves (ii).

Finally, for every fixed $0<r<1$, we have
\[
\sup_{a\in\mathbb{D}}\sup_{|z|\le r}|F_a(z)|
\le \log\frac{8}{1-r}+\frac{\pi}{2}.
\]
Thus, whenever $|I_n|\to 0$,
\[
\sup_{|z|\le r}|G_{I_n}(z)|
\le
\frac{\bigl(\log(8/(1-r))+\pi/2\bigr)^2}
     {\log(2/|I_n|)}
\to 0.
\]
This proves (iii) and completes the proof.
\end{proof}

\begin{proposition}
\label{prop:necessity}
Let $K$ be an admissible weight, and let $\mu$ be a positive Borel measure on $\mathbb{D}$.
\begin{enumerate}
\item If the operator $J_\mu:Q_K\to T_K^\infty(\mu)$ is bounded, then
\begin{equation}
\label{eq:nec-bounded}
\sup_{I\subset\mathbb{T}}
\left(\log\frac{2}{|I|}\right)^2
\int_{S(I)}
\frac{K\bigl((1-|z|)/|I|\bigr)}{K(1-|z|)}\,d\mu(z)
\lesssim
\|J_\mu\|_{Q_K\to T_K^\infty(\mu)}^2
<\infty.
\end{equation}

\item If the operator $J_\mu:Q_K\to T_K^\infty(\mu)$ is compact, then inequality \eqref{eq:nec-bounded} holds, and additionally
\begin{equation}
\label{eq:nec-compact}
\lim_{|I|\to 0}
\left(\log\frac{2}{|I|}\right)^2
\int_{S(I)}
\frac{K\bigl((1-|z|)/|I|\bigr)}{K(1-|z|)}\,d\mu(z)
=0.
\end{equation}
\end{enumerate}
\end{proposition}

\begin{proof}
We first prove statement (i). Fix an arbitrary arc $I\subset\mathbb{T}$. From parts (i) and (ii) of Lemma~\ref{lem:log-test}, we have the chain of estimates
\begin{align*}
\left(\log\frac{2}{|I|}\right)^2
\int_{S(I)}
\frac{K\bigl((1-|z|)/|I|\bigr)}{K(1-|z|)}\,d\mu(z)
&\lesssim
\int_{S(I)} |F_{a_I}(z)|^2
\frac{K\bigl((1-|z|)/|I|\bigr)}{K(1-|z|)}\,d\mu(z)
\\
&\le
\|J_\mu F_{a_I}\|_{T_K^\infty(\mu)}^2
\\
&\le
\|J_\mu\|_{Q_K\to T_K^\infty(\mu)}^2 \|F_{a_I}\|_{Q_K}^2
\\
&\lesssim
\|J_\mu\|_{Q_K\to T_K^\infty(\mu)}^2.
\end{align*}
Taking the supremum over all arcs $I\subset\mathbb{T}$ gives the required bound \eqref{eq:nec-bounded}.

We now turn to statement (ii). Suppose $J_\mu$ is compact, and choose any sequence of arcs $\{I_n\}$ satisfying $|I_n|\to 0$. By parts (i) and (iii) of Lemma~\ref{lem:log-test}, the sequence $\{G_{I_n}\}$ is bounded in $Q_K$, and it converges to zero uniformly on every compact subset of $\mathbb{D}$. We invoke Lemma~\ref{lem:compact-criterion} together with the lower estimate \eqref{eq:log-test-lower} to obtain
\begin{align*}
\left(\log\frac{2}{|I_n|}\right)^2
\int_{S(I_n)}
\frac{K\bigl((1-|z|)/|I_n|\bigr)}{K(1-|z|)}\,d\mu(z)
&\lesssim
\int_{S(I_n)} |G_{I_n}(z)|^2
\frac{K\bigl((1-|z|)/|I_n|\bigr)}{K(1-|z|)}\,d\mu(z)
\\
&\le
\|J_\mu G_{I_n}\|_{T_K^\infty(\mu)}^2
\to 0
\qquad\text{as }n\to\infty.
\end{align*}
This limit relation verifies condition \eqref{eq:nec-compact}.
\end{proof}

\section{Boundedness and compactness in the subcritical case}
\label{sec:subcritical}
We begin with a weighted Hardy inequality on a rooted dyadic tree $\mathcal{T}$ (cf.\ \cite{ArcozziRochbergSawyer2002}). We write $H\subseteq J$ if $H$ is a descendant of $J$ in $\mathcal{T}$, and $L\supseteq J$ if $L$ is an ancestor of $J$. To each vertex $J\in\mathcal{T}$ we associate two weights $m_J\ge 0$ and $v_J>0$, together with a scale parameter $\ell_J\ge 1$ satisfying
\[
\ell_H\asymp \ell_J+r
\]
whenever $H$ is a descendant of $J$ at relative depth $r\ge 0$.

\begin{theorem}
\label{thm:tree-hardy}
Let $\rho>1$, and assume there exists a constant $C_0>0$ such that
\begin{equation}
\label{eq:tree-hardy-hyp}
\sum_{H\subseteq J} m_H
\le
C_0\,\frac{v_J}{\ell_J^\rho},
\qquad J\in\mathcal{T}.
\end{equation}
Then
\begin{equation}
\label{eq:tree-hardy-conc}
\sum_{J\in\mathcal{T}} m_J
\left|\sum_{L\supseteq J} x_L\right|^2
\lesssim
C_0 \sum_{L\in\mathcal{T}} v_L |x_L|^2
\end{equation}
holds for every sequence $\{x_L\}_{L\in\mathcal{T}}$ satisfying $\sum_{L\in\mathcal{T}} v_L|x_L|^2<\infty$.
\end{theorem}

\begin{proof}
We first treat the case where $\{x_L\}$ has finite support. Let $R$ denote the root of $\mathcal{T}$. Along the chain connecting $R$ to any vertex $J$, an ancestor $L$ at relative depth $r$ satisfies $\ell_L\asymp \ell_R+r\ge 1+r$. Since $\rho>1$,
\[
\sum_{L\supseteq J} \ell_L^{-\rho}
\lesssim
\sum_{r=0}^\infty (1+r)^{-\rho}
<\infty,
\]
and the implied bound is uniform in $J\in\mathcal{T}$. Applying the Cauchy--Schwarz inequality,
\begin{align*}
\left|\sum_{L\supseteq J} x_L\right|^2
&\le
\left(\sum_{L\supseteq J}\ell_L^{-\rho}\right)
\left(\sum_{L\supseteq J}\ell_L^{\rho}|x_L|^2\right)
\lesssim
\sum_{L\supseteq J}\ell_L^{\rho}|x_L|^2.
\end{align*}
Because the sequence is finitely supported, we multiply both sides by $m_J$, sum over $J$, and interchange the order of summation by Fubini's theorem. Using the hypothesis \eqref{eq:tree-hardy-hyp},
\begin{align*}
\sum_{J\in\mathcal{T}} m_J\left|\sum_{L\supseteq J} x_L\right|^2
\lesssim \sum_{J\in\mathcal{T}} m_J \sum_{L\supseteq J}\ell_L^\rho |x_L|^2 
=\sum_{L\in\mathcal{T}} \ell_L^\rho |x_L|^2 \sum_{J\subseteq L} m_J
\le C_0 \sum_{L\in\mathcal{T}} v_L |x_L|^2.
\end{align*}

Now suppose $\{x_L\}_{L\in\mathcal{T}}$ is an arbitrary sequence with $\sum_{L\in\mathcal{T}} v_L|x_L|^2<\infty$. Write $d(L)\ge 0$ for the depth of the vertex $L$ in $\mathcal{T}$. For each integer $N\ge 0$, define the truncated sequence $\{x_L^{(N)}\}_{L\in\mathcal{T}}$ by
\[
x_L^{(N)}
=
\begin{cases}
x_L, & d(L)\le N,\\
0, & d(L)>N.
\end{cases}
\]
Since $\mathcal{T}$ is a rooted dyadic tree, only finitely many vertices have depth at most $N$, so $\{x_L^{(N)}\}$ is finitely supported. The estimate already established gives
\begin{align*}
\sum_{J\in\mathcal{T}} m_J\left|\sum_{L\supseteq J} x_L^{(N)}\right|^2
&\lesssim
C_0 \sum_{L\in\mathcal{T}} v_L \bigl|x_L^{(N)}\bigr|^2
\le
C_0 \sum_{L\in\mathcal{T}} v_L |x_L|^2.
\end{align*}

Fix a vertex $J\in\mathcal{T}$. Every ancestor $L\supseteq J$ satisfies $d(L)\le d(J)$. Therefore, if $N\ge d(J)$, then $x_L^{(N)}=x_L$ for all $L\supseteq J$, and
\[
\sum_{L\supseteq J} x_L^{(N)}
=
\sum_{L\supseteq J} x_L,
\qquad N\ge d(J).
\]
In particular,
\[
\lim_{N\to\infty} m_J\left|\sum_{L\supseteq J} x_L^{(N)}\right|^2
=
m_J\left|\sum_{L\supseteq J} x_L\right|^2,
\qquad J\in\mathcal{T}.
\]
We apply Fatou's lemma with respect to the counting measure on $\mathcal{T}$:
\begin{align*}
\sum_{J\in\mathcal{T}} m_J\left|\sum_{L\supseteq J} x_L\right|^2
&=
\sum_{J\in\mathcal{T}} \liminf_{N\to\infty}
m_J\left|\sum_{L\supseteq J} x_L^{(N)}\right|^2
\le \liminf_{N\to\infty} \sum_{J\in\mathcal{T}} m_J\left|\sum_{L\supseteq J} x_L^{(N)}\right|^2
\lesssim C_0 \sum_{L\in\mathcal{T}} v_L |x_L|^2.
\end{align*}
This completes the proof of \eqref{eq:tree-hardy-conc}.
\end{proof}

Fix an arc $I\subset\mathbb{T}$, and let $\mathcal{D}(I)$ denote the dyadic tree of half open subarcs obtained by repeatedly bisecting $I$. For each $J\in\mathcal{D}(I)$, define
\[
T(J)
=
\left\{r\zeta\in\mathbb{D}:\zeta\in J,\ 1-|J|\le r<1-\frac{|J|}{2}\right\}.
\]
The intervals $[1-2^{-n}|I|,\,1-2^{-(n+1)}|I|)$ for $n\ge 0$ partition $[1-|I|,\,1)$, so
\[
S(I)=\bigsqcup_{J\in\mathcal{D}(I)}T(J).
\]
For each $J\in\mathcal{D}(I)$, let $\zeta_J$ be its midpoint, and set
\[
z_J=\left(1-\frac{3}{4}|J|\right)\zeta_J\in T(J).
\]
If $J\ne I$, write $\widehat{J}\in\mathcal{D}(I)$ for its dyadic parent, so that $J\subset\widehat{J}$ and $|\widehat{J}|=2|J|$.

For each $J\in\mathcal{D}(I)$, we choose a connected Whitney type region $\widetilde{T}(J)\subset\mathbb{D}$ and an intermediate set $D_J$. These sets satisfy the following conditions, with all implicit constants taken absolute:
\begin{enumerate}
\item $\operatorname{diam}\widetilde{T}(J)\asymp |J|$, and $1-|z|\asymp |J|$ for every $z\in\widetilde{T}(J)$;
\item $T(J)\subset D_J$ and $\overline{D_J}\subset\widetilde{T}(J)$. When $J\ne I$, we also require $z_{\widehat{J}}\in D_J$. Write $\delta_J=\operatorname{dist}(D_J,\partial\widetilde{T}(J))$; then $\delta_J\asymp |J|$. Any two points $z,w\in D_J$ may be joined by a piecewise smooth curve $\gamma\subset D_J$ whose Euclidean length satisfies $\int_\gamma |d\xi|\lesssim |J|$;
\item $\displaystyle\sup_{z\in\mathbb{D}}\sum_{J\in\mathcal{D}(I)}\mathbf{1}_{\widetilde{T}(J)}(z)\lesssim 1$;
\item $\displaystyle\bigcup_{J\in\mathcal{D}(I)}\widetilde{T}(J)\subset S(I^*)$, where $I^*\subset\mathbb{T}$ is concentric with $I$ and $|I^*|=\min\{3|I|,1\}$.
\end{enumerate}

For each dyadic interval $J$, connect the points of $\overline{T(J)}$ to the center point $z_J$ via radial segments and circular arcs lying on the circle of radius $1-\tfrac{3}{4}|J|$. If $J \ne I$, append an additional path from $z_J$ to $z_{\widehat{J}}$, again composed of a radial segment and a circular arc supported over $\widehat{J}$. All such paths have length $O(|J|)$, and every point $z$ on them satisfies $1-|z| \asymp |J|$, i.e., $1-|z|$ is bounded between two fixed positive constants times $|J|$. Let $D_J$ be the union of these paths, including their
endpoints. When $J=\mathbb{T}$, we also join the origin to $z_J$ by a radial segment. By construction,
\[
\frac{|J|}{2}\le 1-|z|\le \frac{3|J|}{2},
\qquad z\in D_J.
\]
Set
\[
\widetilde{T}(J)
=\left\{z\in\mathbb{C}:
\operatorname{dist}(z,D_J)<\frac{|J|}{8}\right\}.
\]
Then
\[
\frac{3|J|}{8}\le 1-|z|\le\frac{13|J|}{8},
\qquad z\in\widetilde{T}(J).
\]
Since every point of $D_J$ can be joined to $z_J$ by a piecewise smooth curve in $D_J$ of length $O(|J|)$, conditions (i) and (ii) follow.

To verify (iii), fix $z\in\mathbb{D}$. If
$z\in\widetilde{T}(J)$, then (i) implies that
\[
|J|\asymp 1-|z|
\qquad\text{and}\qquad
T(J)\subset D(z,C(1-|z|))
\]
for some absolute constant $C>0$. Since the sets
$T(J)$ are pairwise disjoint and
$\operatorname{Area}(T(J))\asymp |J|^2$, we obtain
\begin{align*}
(1-|z|)^2
\sum_{J\in\mathcal{D}(I)}
\mathbf{1}_{\widetilde{T}(J)}(z)
&\asymp
\sum_{\substack{J\in\mathcal{D}(I)\\
z\in\widetilde{T}(J)}}
\operatorname{Area}(T(J))
\\
&\lesssim (1-|z|)^2.
\end{align*}
This proves (iii).

To prove (iv), it suffices to consider the case
$3|I|<1$, since otherwise $S(I^*)=\mathbb{D}$.
Let $z\in\widetilde{T}(J)$ and choose $w\in D_J$
such that $|z-w|<|J|/8$. By construction,
\[
1-|w|\le |I|,
\qquad \frac{w}{|w|}\in\overline{I}.
\]
Consequently,
\[
1-|z|
\le 1-|w|+|z-w|
\le \frac{9}{8}|I|<3|I|.
\]
Moreover, since $|w|>2/3$, we have
\[
\left|\frac{z}{|z|}-\frac{w}{|w|}\right|
\le \frac{2|z-w|}{|w|}
<\frac{3}{8}|I|.
\]
It follows that $z/|z|\in I^*$, and hence
$z\in S(I^*)$. This proves (iv).

The following two lemmas provide a local oscillation
estimate for analytic functions and a weighted integral
estimate for functions in $Q_K$, respectively.

\begin{lemma}
\label{lem:whitney-osc}
Let $f\in H(\mathbb{D})$, and take any $J\in\mathcal{D}(I)$. Then
\begin{equation}
\label{eq:whitney-osc-in}
|f(z)-f(z_J)|^2
\lesssim
\int_{\widetilde{T}(J)} |f'(\zeta)|^2\,dA(\zeta),
\qquad z\in T(J).
\end{equation}
If additionally $J\ne I$, then
\begin{equation}
\label{eq:whitney-osc-step}
|f(z_J)-f(z_{\widehat{J}})|^2
\lesssim
\int_{\widetilde{T}(J)} |f'(\zeta)|^2\,dA(\zeta).
\end{equation}
\end{lemma}

\begin{proof}
Fix a choice of $J\in\mathcal{D}(I)$. For every point $\xi\in D_J$, the disk $D(\xi,\delta_J)$ is contained in $\widetilde{T}(J)$. The function $|f'|^2$ is subharmonic, and $\delta_J$ is comparable to $|J|$. Applying the area mean value inequality,
\begin{align*}
|f'(\xi)|^2
&\le
\frac{1}{\delta_J^2}\int_{D(\xi,\delta_J)} |f'(\zeta)|^2\,dA(\zeta)
\le
\frac{1}{\delta_J^2}\int_{\widetilde{T}(J)} |f'(\zeta)|^2\,dA(\zeta)
\asymp
\frac{1}{|J|^2}\int_{\widetilde{T}(J)} |f'(\zeta)|^2\,dA(\zeta).
\end{align*}
Taking the supremum over $\xi\in D_J$, we obtain
\[
\sup_{\xi\in D_J}|f'(\xi)|^2
\lesssim
\frac{1}{|J|^2}\int_{\widetilde{T}(J)} |f'(\zeta)|^2\,dA(\zeta).
\]

Now choose two points $z,w\in D_J$. There exists a piecewise smooth curve $\gamma\subset D_J$ connecting $w$ to $z$, whose length satisfies $\int_\gamma |d\xi|\lesssim |J|$. We estimate the difference of $f$ along this curve:
\begin{align*}
|f(z)-f(w)|
&=
\left|\int_{\gamma} f'(\xi)\,d\xi\right|
\le
\int_{\gamma} |f'(\xi)|\,|d\xi|
\lesssim
|J|\sup_{\xi\in D_J}|f'(\xi)|
\lesssim
\left(\int_{\widetilde{T}(J)} |f'(\zeta)|^2\,dA(\zeta)\right)^{1/2}.
\end{align*}
Squaring both sides gives
\[
|f(z)-f(w)|^2
\lesssim
\int_{\widetilde{T}(J)} |f'(\zeta)|^2\,dA(\zeta),
\qquad z,w\in D_J.
\]
The first inequality \eqref{eq:whitney-osc-in} follows by setting $w=z_J$ and allowing $z$ to vary in $T(J)$. When $J\ne I$, we may take $z=z_J$ and $w=z_{\widehat{J}}$, which yields \eqref{eq:whitney-osc-step}.
\end{proof}

\begin{lemma}
\label{lem:qk-energy}
Let $f\in Q_K$, and let $I\subset\mathbb{T}$ be any arc. Then
\begin{equation}
\label{eq:qk-tree-energy}
\sum_{J\in\mathcal{D}(I)}
K\!\left(\frac{|J|}{|I|}\right)
\int_{\widetilde{T}(J)} |f'(z)|^2\,dA(z)
\lesssim
\|f\|_{Q_K,*}^2.
\end{equation}
\end{lemma}

\begin{proof}
Since $1-|z|\asymp |J|$ for $z\in\widetilde{T}(J)$
and $|I^*|\asymp |I|$, the doubling condition
\eqref{eq:K-doubling} and the monotonicity of $K$ yield
\[
K\!\left(\frac{|J|}{|I|}\right)
\asymp
K\!\left(\frac{1-|z|}{|I^*|}\right),
\qquad z\in\widetilde{T}(J).
\]
The sets $\{\widetilde{T}(J)\}_{J\in\mathcal{D}(I)}$ have uniformly finite overlap, and their union is contained in $S(I^*)$. Substitute the preceding comparison and apply the equivalence \eqref{eq:QK-equiv}:
\begin{align*}
\sum_{J\in\mathcal{D}(I)}
K\!\left(\frac{|J|}{|I|}\right)
\int_{\widetilde{T}(J)} |f'(z)|^2\,dA(z)
&\lesssim
\sum_{J\in\mathcal{D}(I)}
\int_{\widetilde{T}(J)} |f'(z)|^2
K\!\left(\frac{1-|z|}{|I^*|}\right)dA(z)
\\
&\lesssim
\int_{S(I^*)} |f'(z)|^2
K\!\left(\frac{1-|z|}{|I^*|}\right)dA(z)
\lesssim
\|f\|_{Q_K,*}^2. \qedhere
\end{align*}
\end{proof}

We are now ready to prove Theorem~\ref{thm:main-subcritical}.
\begin{proof}[Proof of Theorem~\ref{thm:main-subcritical}]
\textup{(i)} The necessity of condition \eqref{eq:main-bounded} and the lower estimate in \eqref{eq:main-norm-equiv} follow directly from part (i) of Proposition~\ref{prop:necessity}. We now establish sufficiency. Assume
\[
M_\mu
=
\sup_{H\subset\mathbb{T}}
\left(\log\frac{2}{|H|}\right)^2
\int_{S(H)}
\frac{K\bigl((1-|z|)/|H|\bigr)}{K(1-|z|)}\,d\mu(z)
<\infty.
\]
Fix an arc $I\subset\mathbb{T}$, and define the localized measure
\[
d\sigma_I(z)
=
\mathbf{1}_{S(I)}(z)\,
\frac{K\bigl((1-|z|)/|I|\bigr)}{K(1-|z|)}\,d\mu(z).
\]

Take any subarc $J\subseteq I$. For every point $z\in S(J)$, we have $0<(1-|z|)/|J|\le 1$, and the elementary identity
\[
\frac{1-|z|}{|I|}
=
\frac{|J|}{|I|}\cdot\frac{1-|z|}{|J|}.
\]
Using the definition of $\phi_K$ in \eqref{eq:intro-phiK},
\[
K\!\left(\frac{1-|z|}{|I|}\right)
\le
\phi_K\!\left(\frac{|J|}{|I|}\right)
K\!\left(\frac{1-|z|}{|J|}\right).
\]
Since $S(J)\subseteq S(I)$, the preceding inequality and
the definition of $M_\mu$ give
\begin{equation}
\label{eq:subcritical-sigma-pre}
\sigma_I(S(J))
\le
\phi_K\!\left(\frac{|J|}{|I|}\right)\sigma_J(S(J))
\le
M_\mu\,
\frac{\phi_K(|J|/|I|)}
{\bigl(\log(2/|J|)\bigr)^2}.
\end{equation}
By \eqref{eq:main-defect} and the inequalities
\[
\log\frac{e|I|}{|J|}
\le \log\frac{e}{|J|}
\lesssim \log\frac{2}{|J|},
\]
we obtain
\begin{align}
\sigma_I(S(J))
&\lesssim
M_\mu\,
\frac{K(|J|/|I|)
\bigl(\log(e|I|/|J|)\bigr)^{\theta}}
{\bigl(\log(2/|J|)\bigr)^2}
\nonumber\\
&\lesssim
M_\mu\,
\frac{K(|J|/|I|)}
{\bigl(\log(2/|J|)\bigr)^{2-\theta}},
\qquad J\subseteq I.
\label{eq:subcritical-sigma-bound}
\end{align}

We now apply Theorem~\ref{thm:tree-hardy} to the dyadic
tree $\mathcal{D}(I)$. For each $J\in\mathcal{D}(I)$, set
\[
m_J=\sigma_I(T(J)),
\qquad
v_J=K\!\left(\frac{|J|}{|I|}\right),
\qquad
\ell_J=\frac{\log(2/|J|)}{\log 2}.
\]
Clearly, $\ell_J\ge 1$. If $H$ is a descendant of $J$
at relative depth $r$, then $|H|=2^{-r}|J|$, and hence
$\ell_H=\ell_J+r$. Moreover, since
\[
S(J)=\bigsqcup_{H\in\mathcal{D}(J)}T(H),
\]
it follows from \eqref{eq:subcritical-sigma-bound} that
\[
\sum_{H\subseteq J}m_H
=\sigma_I(S(J))
\lesssim
M_\mu\,\frac{v_J}{\ell_J^{2-\theta}}.
\]
Thus, condition \eqref{eq:tree-hardy-hyp} is satisfied
with $\rho=2-\theta>1$.

Let $f\in Q_K$ and set
\[
d_J=\int_{\widetilde{T}(J)}
|f'(\zeta)|^2\,dA(\zeta).
\]
By Lemma~\ref{lem:qk-energy},
\[
\sum_{J\in\mathcal{D}(I)}v_Jd_J
\lesssim \|f\|_{Q_K,*}^2<\infty.
\]
Hence Theorem~\ref{thm:tree-hardy} applies with
$x_J=d_J^{1/2}$.

Take the dyadic chain $I=J_0\supset J_1\supset\cdots\supset J_m=J$ connecting $I$ to $J$. A telescoping argument based on Lemma~\ref{lem:whitney-osc} controls the oscillation of $f$:
\begin{align*}
|f(z)-f(z_I)|
&\le
|f(z)-f(z_J)|
+\sum_{\ell=1}^m |f(z_{J_\ell})-f(z_{J_{\ell-1}})|
\\
&\lesssim
\sum_{L\supseteq J} d_L^{1/2},
\qquad z\in T(J).
\end{align*}

The region $S(I)$ decomposes disjointly as $\bigsqcup_{J\in\mathcal{D}(I)}T(J)$. Integrate the squared oscillation against $\sigma_I$, and then invoke Theorem~\ref{thm:tree-hardy} together with Lemma~\ref{lem:qk-energy}:
\begin{align}
\int_{S(I)} |f(z)-f(z_I)|^2\,d\sigma_I(z)
&\lesssim
\sum_{J\in\mathcal{D}(I)} m_J \left(\sum_{L\supseteq J} d_L^{1/2}\right)^2
\nonumber\\
&\lesssim
M_\mu \sum_{L\in\mathcal{D}(I)} K\!\left(\frac{|L|}{|I|}\right) d_L
\nonumber\\
&\lesssim
M_\mu \|f\|_{Q_K,*}^2.
\label{eq:subcritical-osc}
\end{align}

For the base point $z_I$, we have $1-|z_I|\asymp |I|$. Lemma~\ref{lem:QK-growth} provides the pointwise bound
\[
|f(z_I)|
\lesssim
\|f\|_{Q_K}\log\frac{2}{|I|}.
\]
Therefore,
\begin{align}
|f(z_I)|^2\sigma_I(S(I))
&\lesssim
\|f\|_{Q_K}^2
\left(\log\frac{2}{|I|}\right)^2
\int_{S(I)} \frac{K\bigl((1-|z|)/|I|\bigr)}{K(1-|z|)}\,d\mu(z)
\nonumber\\
&\le
M_\mu \|f\|_{Q_K}^2.
\label{eq:subcritical-base}
\end{align}

We combine \eqref{eq:subcritical-osc} and \eqref{eq:subcritical-base} using the elementary inequality
\[
|f(z)|^2\le 2|f(z)-f(z_I)|^2+2|f(z_I)|^2.
\]
This yields
\[
\int_{S(I)} |f(z)|^2
\frac{K\bigl((1-|z|)/|I|\bigr)}{K(1-|z|)}\,d\mu(z)
\lesssim
M_\mu \|f\|_{Q_K}^2.
\]
Taking the supremum over all arcs $I\subset\mathbb{T}$ shows that the embedding operator $J_\mu$ is bounded, with
\[
\|J_\mu\|_{Q_K\to T_K^\infty(\mu)}^2\lesssim M_\mu.
\]
This finishes the proof of part (i).

\medskip
\noindent\textup{(ii)} Necessity follows from part (ii) of Proposition~\ref{prop:necessity}. For sufficiency, assume both \eqref{eq:main-bounded} and \eqref{eq:main-compact} hold. For $0<r<1$, define the truncated measure $\mu_r=\mathbf{1}_{\{|z|>r\}}\mu$. Our first goal is to verify
\begin{equation}
\label{eq:cutoff-vanish}
\lim_{r\to 1^-}
\sup_{I\subset\mathbb{T}}
\left(\log\frac{2}{|I|}\right)^2
\int_{S(I)}
\frac{K\bigl((1-|z|)/|I|\bigr)}{K(1-|z|)}\,d\mu_r(z)
=0.
\end{equation}

Fix a small parameter $\delta\in(0,1)$. Consider arcs satisfying $|I|\le\delta$ first. In this case,
\[
\left(\log\frac{2}{|I|}\right)^2
\int_{S(I)}
\frac{K\bigl((1-|z|)/|I|\bigr)}{K(1-|z|)}\,d\mu_r(z)
\le
\sup_{|H|\le\delta}
\left(\log\frac{2}{|H|}\right)^2
\int_{S(H)}
\frac{K\bigl((1-|z|)/|H|\bigr)}{K(1-|z|)}\,d\mu(z).
\]
Next take arcs with $|I|>\delta$. If $z\in S(I)$, then
\[
\frac{K\bigl((1-|z|)/|I|\bigr)}{K(1-|z|)}
\le
\phi_K\!\left(\frac{1}{|I|}\right)
\le
\phi_K\!\left(\frac{1}{\delta}\right),
\]
so
\[
\left(\log\frac{2}{|I|}\right)^2
\int_{S(I)}
\frac{K\bigl((1-|z|)/|I|\bigr)}{K(1-|z|)}\,d\mu_r(z)
\le
\left(\log\frac{2}{\delta}\right)^2
\phi_K\!\left(\frac{1}{\delta}\right)
\mu\bigl(\{z\in\mathbb{D}:|z|>r\}\bigr).
\]
Testing with $I=\mathbb{T}$ gives $\mu(\mathbb{D})\le (\log 2)^{-2}M_\mu<\infty$. Consequently, $\mu(\{|z|>r\})\to 0$ as $r\to 1^-$. Let $r\to 1^-$ for fixed $\delta$, and then send $\delta\to 0^+$ while appealing to \eqref{eq:main-compact}. The limit \eqref{eq:cutoff-vanish} follows.

Now define the truncated operator $A_r:Q_K\to T_K^\infty(\mu)$ by $A_r f=\mathbf{1}_{\{|z|\le r\}}f$. For any two functions $f,h\in Q_K$,
\begin{align*}
\|A_r f-A_r h\|_{T_K^\infty(\mu)}^2
&=
\sup_{I\subset\mathbb{T}}
\int_{S(I)\cap\{|z|\le r\}} |f(z)-h(z)|^2
\frac{K\bigl((1-|z|)/|I|\bigr)}{K(1-|z|)}\,d\mu(z)
\\
&\le
\left(\sup_{|z|\le r}|f(z)-h(z)|^2\right)
\sup_{I\subset\mathbb{T}}
\int_{S(I)}
\frac{K\bigl((1-|z|)/|I|\bigr)}{K(1-|z|)}\,d\mu(z)
\\
&\le
\frac{M_\mu}{(\log 2)^2}
\sup_{|z|\le r}|f(z)-h(z)|^2.
\end{align*}
By Lemma~\ref{lem:QK-growth} and Montel's theorem, every bounded sequence in $Q_K$ admits a subsequence that converges uniformly on the compact disk $\{|z|\le r\}$. Its image under $A_r$ is therefore Cauchy in $T_K^\infty(\mu)$, so each $A_r$ is compact.

We apply part (i) to the measure $\mu_r$. This gives
\begin{align*}
\|(J_\mu-A_r)f\|_{T_K^\infty(\mu)}^2
&=
\|f\|_{T_K^\infty(\mu_r)}^2
\lesssim
\left(
\sup_{I\subset\mathbb{T}}
\left(\log\frac{2}{|I|}\right)^2
\int_{S(I)}
\frac{K\bigl((1-|z|)/|I|\bigr)}{K(1-|z|)}\,d\mu_r(z)
\right)
\|f\|_{Q_K}^2.
\end{align*}
Equation \eqref{eq:cutoff-vanish} implies $\|J_\mu-A_r\|_{Q_K\to T_K^\infty(\mu)}\to 0$ as $r\to 1^-$. Hence $J_\mu$ is the norm limit of a sequence of compact operators, and it is compact itself.
\end{proof}

\section{Applications to logarithmic weights, Volterra operators, and multipliers}
\label{sec:applications}
We present four applications of Theorem~\ref{thm:main-subcritical}.  As the first example, take $K(t)=t^p$ with $p>0$. In this case, $\phi_K(s)=s^p=K(s)$, so condition \eqref{eq:main-defect} holds with $\theta=0$. A direct computation yields
\[
\frac{K\bigl((1-|z|)/|I|\bigr)}{K(1-|z|)}
=
\frac{1}{|I|^p}.
\]
Theorem~\ref{thm:main-subcritical} therefore recovers Xiao's logarithmic $Q_p$ Carleson embedding theorem \cite[Theorem~1.1]{Xiao2008}. The proof given here relies on dyadic tree Hardy inequalities instead of the capacity theory developed for weighted Dirichlet spaces.

Our second application concerns two logarithmic perturbations of the
power weight $t^p$. For $p>0$, $\alpha\ge 0$ and $c>0$, set
\[
K_{p,\alpha}^{\pm}(t)
=t^p\left(1+\frac{\log(1/t)}{c}\right)^{\pm\alpha},
\qquad 0<t\le 1,
\]
and extend both functions by setting $K_{p,\alpha}^{\pm}(0)=0$
and $K_{p,\alpha}^{\pm}(t)=1$ for $t>1$.

\begin{proposition}
\label{prop:log-weights}
The following statements hold.
\begin{enumerate}
\item The weight $K_{p,\alpha}^+$ is admissible if and only if
$pc\ge\alpha$. In this case,
\[
\frac{\phi_{K_{p,\alpha}^+}(s)}{K_{p,\alpha}^+(s)}=1,
\qquad 0<s\le 1.
\]
\item The weight $K_{p,\alpha}^-$ is admissible for every $c>0$,
and
\[
\frac{\phi_{K_{p,\alpha}^-}(s)}{K_{p,\alpha}^-(s)}
=\left(1+\frac{\log(1/s)}{c}\right)^\alpha
\asymp \left(\log\frac{e}{s}\right)^\alpha,
\qquad 0<s\le 1.
\]
\end{enumerate}
Consequently, Theorem~\ref{thm:main-subcritical} applies to
$K_{p,\alpha}^+$ whenever $pc\ge\alpha$ and to $K_{p,\alpha}^-$
whenever $0\le\alpha<1$.
\end{proposition}

\begin{proof}
Both functions are continuous on $[0,\infty)$ and positive
on $(0,\infty)$. For $0<t<1$,
\[
t\frac{d}{dt}\log K_{p,\alpha}^{\pm}(t)
=p\mp\frac{\alpha}{c+\log(1/t)}.
\]
Thus $K_{p,\alpha}^-$ is nondecreasing for every $c>0$,
whereas $K_{p,\alpha}^+$ is nondecreasing if and only if
$pc\ge\alpha$. We impose this last restriction only when
considering $K_{p,\alpha}^+$.

For $s>1$, the quotient in \eqref{eq:intro-phiK} is
nonincreasing on $[1/s,1]$, since its numerator is constant
there. Hence, for every $s>0$, it suffices to take the
supremum over $0<t\le\min\{1,1/s\}$. On this interval,
\[
\frac{K_{p,\alpha}^{\pm}(st)}{K_{p,\alpha}^{\pm}(t)}
=s^p\left(1-\frac{\log s}{c+\log(1/t)}\right)^{\pm\alpha}.
\]
The expression in parentheses tends to $1$ as $t$ tends to $0$.
For $0<s<1$, it increases to $1+\log(1/s)/c$ at $t=1$.
For $s>1$, it decreases to $c/(c+\log s)$ at $t=1/s$.
Taking the supremum gives
\[
\phi_{K_{p,\alpha}^+}(s)=K_{p,\alpha}^+(s),
\qquad
\phi_{K_{p,\alpha}^-}(s)=s^p,
\qquad 0<s\le 1,
\]
and
\[
\phi_{K_{p,\alpha}^+}(s)=s^p,
\qquad
\phi_{K_{p,\alpha}^-}(s)
=s^p\left(1+\frac{\log s}{c}\right)^\alpha,
\qquad s\ge 1.
\]
The asserted ratios follow since
$1+\log(1/s)/c\asymp\log(e/s)$ for $0<s\le 1$ and fixed $c>0$.

For either weight $K$, the substitutions $s=e^{-u}$ and $s=e^u$
in the respective integrals give
\[
\int_0^1\frac{\phi_K(s)}{s}\,ds
+\int_1^\infty\frac{\phi_K(s)}{s^{1+2p}}\,ds
\le 2\int_0^\infty e^{-pu}\left(1+\frac{u}{c}\right)^\alpha du
<\infty.
\]
Thus \eqref{eq:admissible-phi} holds with $\sigma=2p$.
The doubling condition \eqref{eq:K-doubling} follows from
$\phi_K(2)<\infty$, and the remaining integrability condition
follows from $0\le K\le 1$.
\end{proof}

Third, we apply Theorem~\ref{thm:main-subcritical} to Volterra-type integral operators. In \cite{LiWulan2010}, a pointwise logarithmic weight inside the box integral yields a sufficient condition, while a box-scale logarithmic factor outside the integral gives a necessary condition. The general non-testing characterizations developed in \cite{CaoJiangLi2026} close this gap by means of capacity theory. The following corollary establishes an explicit single-box equivalence under the structural assumption \eqref{eq:main-defect}.

Consider the operator
\[
V_g f(z)
=
\int_0^z f(\zeta)g'(\zeta)\,d\zeta,
\qquad z\in\mathbb{D},
\]
associated with   $g\in H(\mathbb{D})$; see \cite{LiWulan2010,CaoJiangLi2026}.

\begin{corollary}
\label{cor:volterra}
Let $K$ be an admissible weight satisfying \eqref{eq:main-defect} for some $0\le\theta<1$, and let $g\in H(\mathbb{D})$.
\begin{enumerate}
\item The operator $V_g:Q_K\to Q_K$ is bounded if and only if
\begin{equation}
\label{eq:volterra-bounded}
\sup_{I\subset\mathbb{T}}
\left(\log\frac{2}{|I|}\right)^2
\int_{S(I)} |g'(z)|^2
K\!\left(\frac{1-|z|}{|I|}\right)dA(z)
<\infty.
\end{equation}

\item The operator $V_g:Q_K\to Q_K$ is compact if and only if \eqref{eq:volterra-bounded} holds and
\begin{equation}
\label{eq:volterra-compact}
\lim_{|I|\to 0}
\left(\log\frac{2}{|I|}\right)^2
\int_{S(I)} |g'(z)|^2
K\!\left(\frac{1-|z|}{|I|}\right)dA(z)
=0.
\end{equation}
\end{enumerate}
\end{corollary}

\begin{proof}
Define the positive Borel measure
\[
d\mu_{K,g}(z)=K(1-|z|)|g'(z)|^2\,dA(z)
\]
on the unit disk $\mathbb{D}$. Since $V_g f(0)=0$ and $(V_g f)'=fg'$, the norm equivalence \eqref{eq:QK-equiv} implies, for every $f\in Q_K$,
\begin{align*}
\|V_g f\|_{Q_K}^2
&\asymp
\sup_{I\subset\mathbb{T}}
\int_{S(I)} |f(z)|^2 |g'(z)|^2
K\!\left(\frac{1-|z|}{|I|}\right)dA(z)
\\
&=
\sup_{I\subset\mathbb{T}}
\int_{S(I)} |f(z)|^2
\frac{K\bigl((1-|z|)/|I|\bigr)}{K(1-|z|)}\,d\mu_{K,g}(z)
\\
&=
\|J_{\mu_{K,g}}f\|_{T_K^\infty(\mu_{K,g})}^2,
\end{align*}
where the equivalence constants do not depend on $f$. By linearity,
\[
\|V_g f-V_g h\|_{Q_K}
\asymp
\|J_{\mu_{K,g}}f-J_{\mu_{K,g}}h\|_{T_K^\infty(\mu_{K,g})},
\qquad f,h\in Q_K.
\]
It follows that $V_g:Q_K\to Q_K$ is bounded, respectively compact, exactly when $J_{\mu_{K,g}}:Q_K\to T_K^\infty(\mu_{K,g})$ has the corresponding property. Applying Theorem~\ref{thm:main-subcritical} to $\mu_{K,g}$ and observing
\[
\int_{S(I)}
\frac{K\bigl((1-|z|)/|I|\bigr)}{K(1-|z|)}\,d\mu_{K,g}(z)
=
\int_{S(I)} |g'(z)|^2 K\!\left(\frac{1-|z|}{|I|}\right)dA(z)
\]
produces the conditions \eqref{eq:volterra-bounded} and \eqref{eq:volterra-compact}.
\end{proof}

Fourth, Corollary~\ref{cor:volterra} immediately yields a characterization of pointwise multipliers of $Q_K$. This gives a positive answer, in the subcritical regime, to the multiplier problem discussed in \cite[Section~3.4]{BaoWulan2021} and \cite{CaoJiangLi2026}. For $g\in H(\mathbb{D})$, write $M_g f=gf$ for the multiplication operator induced by $g$, and let $H^\infty$ denote the space of bounded holomorphic functions on $\mathbb{D}$, with norm $\|g\|_\infty=\sup_{z\in\mathbb{D}}|g(z)|$.

\begin{corollary}
\label{cor:multipliers}
Let $K$ be an admissible weight satisfying \eqref{eq:main-defect} for some $0\le\theta<1$, and let $g\in H(\mathbb{D})$. Then the multiplication operator $M_g:Q_K\to Q_K$ is bounded if and only if $g\in H^\infty$ and
\begin{equation}
\label{eq:multiplier-bounded}
\sup_{I\subset\mathbb{T}}
\left(\log\frac{2}{|I|}\right)^2
\int_{S(I)} |g'(z)|^2
K\!\left(\frac{1-|z|}{|I|}\right)dA(z)
<\infty.
\end{equation}
\end{corollary}

\begin{proof}
Introduce the integral operator
\[
I_g f(z)
=
\int_0^z f'(\zeta)g(\zeta)\,d\zeta,
\qquad z\in\mathbb{D}.
\]
By the product rule, for every holomorphic function $f\in H(\mathbb{D})$,
\begin{equation}
\label{eq:multiplier-split}
(M_g f)'(z)
=
f(z)g'(z)+f'(z)g(z)
=
(V_g f)'(z)+(I_g f)'(z).
\end{equation}

First assume $g\in H^\infty$ and that \eqref{eq:multiplier-bounded} holds. The bound $|(I_g f)'(z)|=|g(z)||f'(z)|\le\|g\|_\infty|f'(z)|$, together with the definition of $\|\cdot\|_{Q_K,*}$, gives
\[
\|I_g f\|_{Q_K,*}
\le
\|g\|_\infty\|f\|_{Q_K,*},
\qquad f\in Q_K.
\]
Corollary~\ref{cor:volterra}(i) also guarantees that $V_g:Q_K\to Q_K$ is bounded. Using the decomposition \eqref{eq:multiplier-split} and the triangle inequality,
\begin{align*}
\|M_g f\|_{Q_K}
&=
|g(0)f(0)| + \|M_g f\|_{Q_K,*}
\\
&\le
\|g\|_\infty |f(0)| + \|V_g f\|_{Q_K,*} + \|I_g f\|_{Q_K,*}
\\
&\le
\bigl(\|g\|_\infty + \|V_g\|_{Q_K\to Q_K}\bigr)\|f\|_{Q_K}.
\end{align*}
Hence $M_g:Q_K\to Q_K$ is bounded.

Conversely, suppose $M_g:Q_K\to Q_K$ is bounded. For each $z\in\mathbb{D}$, the point-evaluation functional $\delta_z(f)=f(z)$ belongs to $Q_K^*$ by Lemma~\ref{lem:QK-growth}. It is nontrivial because the constant function $1$ lies in $Q_K$ and satisfies $\delta_z(1)=1$. Since
\[
(M_g^*\delta_z)(f)
=
\delta_z(gf)
=
g(z)f(z)
=
g(z)\delta_z(f),
\qquad f\in Q_K,
\]
we obtain $M_g^*\delta_z=g(z)\delta_z$. Taking dual norms,
\[
|g(z)|\,\|\delta_z\|_{Q_K^*}
=
\|M_g^*\delta_z\|_{Q_K^*}
\le
\|M_g^*\|_{Q_K^*\to Q_K^*}\,\|\delta_z\|_{Q_K^*}
=
\|M_g\|_{Q_K\to Q_K}\,\|\delta_z\|_{Q_K^*}.
\]
This yields $|g(z)|\le\|M_g\|_{Q_K\to Q_K}$ for all $z\in\mathbb{D}$, so $g\in H^\infty$. It follows again that $\|I_g f\|_{Q_K,*}\le\|g\|_\infty\|f\|_{Q_K,*}$. From \eqref{eq:multiplier-split} and $V_g f(0)=0$,
\begin{align*}
\|V_g f\|_{Q_K}
=
\|V_g f\|_{Q_K,*}
&\le
\|M_g f\|_{Q_K,*} + \|I_g f\|_{Q_K,*}
\\
&\le
\bigl(\|M_g\|_{Q_K\to Q_K} + \|g\|_\infty\bigr)\|f\|_{Q_K}.
\end{align*}
Thus $V_g:Q_K\to Q_K$ is bounded, and Corollary~\ref{cor:volterra}(i) now gives condition \eqref{eq:multiplier-bounded}.
\end{proof}

\begin{remark}
For general admissible weights without the structural restriction \eqref{eq:main-defect}, Cao, Jiang, and Li \cite{CaoJiangLi2026} characterized Volterra operators and pointwise multipliers on $Q_K$ in terms of dyadic capacity. Corollaries~\ref{cor:volterra} and \ref{cor:multipliers} show that, in the subcritical case $\theta<1$, those capacity conditions reduce to the simpler single box logarithmic conditions \eqref{eq:volterra-bounded}--\eqref{eq:multiplier-bounded}. At the critical endpoint $K_*$ appearing in \eqref{eq:intro-Kstar}, \cite[Proposition~5.9]{CaoJiangLi2026} treats a weight that agrees with $K_*$ on $[0,1]$ and admits an admissible extension beyond $1$. That result provides a symbol $g\in H^\infty$ satisfying \eqref{eq:multiplier-bounded} which is nevertheless not a multiplier of $Q_{K_*}$. This demonstrates that the assumption $\theta<1$ is sharp also for Corollary~\ref{cor:multipliers}.
\end{remark}

\section{Sharpness at the critical endpoint}
\label{sec:critical}

We now prove Theorem~\ref{thm:main-critical} for the weight $K_*$ defined in \eqref{eq:intro-Kstar}.
Taking $p=1/2$, $\alpha=1$ and $c=1$ in
Proposition~\ref{prop:log-weights}\textup{(ii)}, we see that
$K_*$ is admissible and $\phi_{K_*}(s)=s^{1/2}$ for $0<s\le 1$.
Hence
\begin{equation}
\label{eq:crit-quotient}
\frac{\phi_{K_*}(s)}{K_*(s)}
=
1+\log\frac{1}{s}
=
\log\frac{e}{s},
\qquad 0<s\le 1.
\end{equation}

The core strategy is to build a separated $B$-adic Cantor tree of arcs
$\mathcal{F}=\bigcup_{n\ge n_0}\mathcal{F}_n$, together with atomic measures supported on the vertices of this tree.
The construction follows the scheme presented in \cite[Section~2.2]{HuLuoXiaoZhou2026} and \cite[Section~5.5]{CaoJiangLi2026}.
We fix the parameters sequentially according to the order
\[
b\ \to\ \delta,\varepsilon\ \to\ G\ \to\ M=2^q\ \to\ n_0,
\]
where $b,G,q,n_0\ge 1$ are taken sufficiently large, while $\delta,\varepsilon>0$ are taken sufficiently small.
In this section, implicit constants may depend on these fixed parameters, but they do not depend on $n$, $k$, $m$, $N$, or the arcs $I\subset\mathbb{T}$. We use $\subset$ and $\subseteq$ interchangeably and reserve $\subsetneq$ for strict inclusion.

We fix $\tau=3/4$, so that the centers of the atomic supports agree with those used in Section~\ref{sec:subcritical}.
The rectangle sizes and separation constants are chosen as in the proof of Lemma~\ref{lem:packet-pointwise}.
The estimates that determine $\delta,\varepsilon$ and $G$ are independent of $M$ and $n_0$.
Once these constants are selected, we may choose $M$ and then $n_0$ to satisfy all remaining inequalities.

Set $B=M^2$ and $h_n=B^{-n}=M^{-2n}$ for $n\ge 0$.
Since $B=2^{2q}$, every $B$-adic arc belongs to the dyadic grid $\mathcal{D}$ on $\mathbb{T}$.
From the definition \eqref{eq:intro-Kstar},
\begin{equation}
\label{eq:crit-Khn}
K_*(h_n)
=
\frac{M^{-n}}{1+n\log B}
\asymp
\frac{M^{-n}}{n+1},
\qquad n\ge 1.
\end{equation}
Define
\[
L_n=\frac{(n+1)^2}{\log(n+2)},
\qquad
e_n=\left\lfloor\frac{\log L_n}{\log(1+M^{-1})}\right\rfloor,
\qquad n\ge 1.
\]
Here and throughout, $\lfloor x\rfloor$ and $\lceil x\rceil$
denote the floor and ceiling functions, respectively.

For $x\ge 1$,
\[
\frac{d}{dx}\log\frac{(x+1)^2}{\log(x+2)}
=
\frac{2}{x+1}-\frac{1}{(x+2)\log(x+2)}
>0,
\]
so the sequence $\{L_n\}$ is strictly increasing.
We compute
\begin{align*}
0
<
\log L_{n+1}-\log L_n
&=
2\log\left(1+\frac{1}{n+1}\right)
-\log\frac{\log(n+3)}{\log(n+2)}
\le
\frac{2}{n+1}.
\end{align*}
Choose $n_0$ large enough so that $2/(n_0+1)<\log(1+M^{-1})$.
Then
\[
0
<
\frac{\log L_{n+1}}{\log(1+M^{-1})}-\frac{\log L_n}{\log(1+M^{-1})}
<1,
\qquad n\ge n_0,
\]
which implies $e_{n+1}-e_n\in\{0,1\}$ for all $n\ge n_0$.

We define the family $\{\mathcal{F}_n\}_{n\ge n_0}$ inductively.
Let $A_{n_0}=\lfloor M^{n_0}L_{n_0}\rfloor$.
We take $n_0$ large enough to ensure
\[
M^{n_0}L_{n_0}\ge 2
\qquad\text{and}\qquad
(G+2)A_{n_0}\le B^{n_0}.
\]
This is possible because $L_n/M^n\to 0$ as $n\to\infty$.
Label all $B^{n_0}$ arcs of length $h_{n_0}$ in cyclic order on $\mathbb{T}$ by $0,1,\dots,B^{n_0}-1$.
Define $\mathcal{F}_{n_0}$ to consist of the arcs with indices
\[
0,\ G+2,\ 2(G+2),\ \ldots,\ (A_{n_0}-1)(G+2).
\]
The inequality $(A_{n_0}-1)(G+2)\le B^{n_0}-(G+2)$ guarantees that any two distinct arcs in $\mathcal{F}_{n_0}$ are separated by at least $G+1$ arcs that are not selected.

The integer $M$ is chosen sufficiently large before fixing $n_0$, so that
\[
\lfloor\delta M^2\rfloor-2\ge (G+2)(M+1).
\]
For each arc $J\in\mathcal{F}_n$, consider its central subarc of length $\delta|J|=\delta M^2 h_{n+1}$.
This subarc contains at least $(G+2)(M+1)$ consecutive $B$-adic subarcs of length $h_{n+1}$.
Number a string of $(G+2)(M+1)$ such subarcs consecutively, starting at $0$.
Retain precisely the subarcs with indices $\ell(G+2)$, where
$0\le \ell<M+e_{n+1}-e_n$ and $\ell$ is an integer.
Thus each parent has $M+e_{n+1}-e_n$ children, with $G+1$ unused subarcs
between consecutive children. Children of distinct parents inherit the
separation of their parents.

For each $J\in\mathcal{F}$, let $n(J)$ denote its generation,
that is, $n(J)=n$ if $J\in\mathcal{F}_n$.
Write $A_n=\#\mathcal{F}_n$. By construction,
\[
A_n
=
A_{n_0}M^{n-n_0}(1+M^{-1})^{e_n-e_{n_0}},
\qquad n\ge n_0.
\]
From the definition of $e_n$ and the bound on $A_{n_0}$,
\[
(1+M^{-1})^{-1}L_n<(1+M^{-1})^{e_n}\le L_n,
\qquad
\frac{1}{2}M^{n_0}L_{n_0}\le A_{n_0}\le M^{n_0}L_{n_0}.
\]
Combining these estimates yields
\begin{equation}
\label{eq:crit-An}
A_n
=
A_{n_0}M^{n-n_0}(1+M^{-1})^{e_n-e_{n_0}}
\asymp
M^n\,\frac{(n+1)^2}{\log(n+2)},
\qquad n\ge n_0,
\end{equation}
with implicit constants independent of $n$ and $n_0$.
Since the branching rule depends only on the generation index $n$, every $J\in\mathcal{F}_k$ satisfies
\begin{equation}
\label{eq:crit-desc}
\#\{H\in\mathcal{F}_n: H\subseteq J\}
=
\frac{A_n}{A_k},
\qquad n\ge k\ge n_0.
\end{equation}
Let $d_{\mathbb{T}}$ denote the normalized shortest arc distance on $\mathbb{T}$, and let $\zeta_J$ be the midpoint of $J$.
The construction gives
\begin{equation}
\label{eq:crit-geom}
d_{\mathbb{T}}(\zeta_H,\zeta_J)\le \frac{1}{2}\delta|J|
\quad(H,J\in\mathcal{F},\ H\subsetneq J)
\qquad\text{and}\qquad
d_{\mathbb{T}}(J,J')\ge G h_n
\quad(J\ne J'\in\mathcal{F}_n).
\end{equation}

Recall the fixed value $\tau=3/4$. For each $J\in\mathcal{F}_n$ with $n\ge n_0$, set
\[
z_J=(1-\tau h_n)\zeta_J.
\]
For $a\ge 1$ and $m\ge n_0$, define
\[
T_m^{(a)}
=
\frac{1}{[\log(m+2)]^a},
\qquad
\Delta_m^{(a)}
=
T_m^{(a)}-T_{m+1}^{(a)}.
\]
We introduce the atomic Borel measure
\begin{equation}
\label{eq:crit-mua}
\mu_a
=
\sum_{m=n_0}^\infty
\frac{\Delta_m^{(a)}}{A_m}
\sum_{H\in\mathcal{F}_m} \delta_{z_H}.
\end{equation}
Then
\[
\mu_a(\mathbb{D})
=
\sum_{m=n_0}^\infty \bigl(T_m^{(a)}-T_{m+1}^{(a)}\bigr)
=
T_{n_0}^{(a)}
<\infty.
\]
Apply the mean value theorem to $g(x)=[\log(x+2)]^{-a}$ on the interval $[m,m+1]$.
There exists some $\xi\in(m,m+1)$ such that
\begin{equation}
\label{eq:crit-Delta-asymp}
\Delta_m^{(a)}
=
\frac{a}{(\xi+2)[\log(\xi+2)]^{a+1}}
\asymp
\frac{1}{(m+1)[\log(m+2)]^{a+1}},
\qquad m\ge n_0.
\end{equation}

Our next goal is to check that $\mu_a$ satisfies the finite logarithmic condition for all $a\ge 1$, and the vanishing condition for all $a>1$.

\begin{lemma}
\label{lem:crit-hull}
There exists a constant $C_B>0$ with the following property.
For every $k\ge n_0$ and every arc $I\subset\mathbb{T}$ satisfying $h_{k+1}<|I|\le h_k$ and $S(I)\cap\operatorname{supp}\mu_a\ne\varnothing$,
we may select at most $C_B$ arcs $J_1,\ldots,J_s\in\mathcal{F}_k$ such that
\[
S(I)\cap\operatorname{supp}\mu_a
\subset
\bigcup_{\nu=1}^s \bigl(S(J_\nu)\cap\operatorname{supp}\mu_a\bigr),
\qquad
1\le\frac{|J_\nu|}{|I|}<B.
\]
Moreover, for every $z\in S(I)\cap S(J_\nu)\cap\operatorname{supp}\mu_a$,
\begin{equation}
\label{eq:hull-ratio}
\frac{K_*\bigl((1-|z|)/|I|\bigr)}{K_*(1-|z|)}
\le
C_B\,\frac{K_*\bigl((1-|z|)/|J_\nu|\bigr)}{K_*(1-|z|)}.
\end{equation}
\end{lemma}

\begin{proof}
Take an atom $z_H=(1-\tau h_m)\zeta_H\in\operatorname{supp}\mu_a$ with $H\in\mathcal{F}_m$.
If $m<k$, then $h_m\ge B h_k$.
Since $\tau B>1$,
\[
1-|z_H|
=
\tau h_m
\ge
\tau B h_k
>
h_k
\ge
|I|,
\]
so $z_H\notin S(I)$.

It follows that every atom in $S(I)\cap\operatorname{supp}\mu_a$ must satisfy $m\ge k$.
Let $J_\nu\in\mathcal{F}_k$ be the unique ancestor of $H$ in generation $k$.
Because $\zeta_H\in H\subset J_\nu$ and $1-|z_H|=\tau h_m<h_k=|J_\nu|$, we have $z_H\in S(J_\nu)$.
Also, $\zeta_H\in I\cap J_\nu$, so $I$ and $J_\nu$ intersect.

Suppose two distinct arcs $J,J'\in\mathcal{F}_k$ both intersect $I$.
Then
\[
d_{\mathbb{T}}(J,J')\le |I|\le h_k.
\]
By \eqref{eq:crit-geom}, distinct arcs in $\mathcal{F}_k$ are separated by at least $G h_k$.
This bounds the number $s$ of such arcs uniformly; in particular, $s=1$ when $G>1$.
For each selected $J_\nu$, the inequality $h_{k+1}<|I|\le h_k=B h_{k+1}$ gives
\[
1\le\frac{|J_\nu|}{|I|}=\frac{h_k}{|I|}<B.
\]

Fix one such $J=J_\nu$ and take $z\in S(I)\cap S(J)\cap\operatorname{supp}\mu_a$.
Set
\[
r=\frac{|J|}{|I|}\in[1,B),
\qquad
x=\frac{1-|z|}{|J|}.
\]
Then $rx=(1-|z|)/|I|\le 1$, so $\log(1/x)-\log r\ge 0$.
We compute
\begin{align*}
\frac{K_*(rx)}{K_*(x)}
&=
r^{1/2}\,\frac{1+\log(1/x)}{1+\log(1/x)-\log r}
=r^{1/2}\left(1+\frac{\log r}{1+\log(1/x)-\log r}\right)\\
&\le
r^{1/2}(1+\log r)
\le
\sqrt{B}\,(1+\log B).
\end{align*}
Multiply both sides by $K_*(x)/K_*(1-|z|)$ to obtain \eqref{eq:hull-ratio}.
We may take $C_B=\max\{2,\sqrt{B}\,(1+\log B)\}$.
\end{proof}

\begin{proposition}
\label{prop:crit-testing}
For every $a\ge 1$, the measure $\mu_a$ satisfies
\begin{equation}
\label{eq:crit-test-finite}
\sup_{I\subset\mathbb{T}}
\left(\log\frac{2}{|I|}\right)^2
\int_{S(I)}
\frac{K_*\bigl((1-|z|)/|I|\bigr)}{K_*(1-|z|)}\,d\mu_a(z)
<\infty.
\end{equation}
If additionally $a>1$, then
\begin{equation}
\label{eq:crit-test-vanish}
\lim_{|I|\to 0}
\left(\log\frac{2}{|I|}\right)^2
\int_{S(I)}
\frac{K_*\bigl((1-|z|)/|I|\bigr)}{K_*(1-|z|)}\,d\mu_a(z)
=0.
\end{equation}
\end{proposition}

\begin{proof}
We first treat the case $a=1$. Fix $J\in\mathcal{F}_k$ with $k\ge n_0$.
As in Lemma~\ref{lem:crit-hull},
\[
S(J)\cap\operatorname{supp}\mu_1
=
\{z_H : n\ge k,\ H\in\mathcal{F}_n,\ H\subset J\}.
\]
For $H\in\mathcal{F}_n$ with $H\subset J$, we have $1-|z_H|=\tau h_n\asymp h_n$ and $|J|=h_k$.
Using \eqref{eq:crit-Khn},
\begin{align}
\frac{K_*\bigl((1-|z_H|)/|J|\bigr)}{K_*(1-|z_H|)}
&\asymp
\frac{K_*(h_{n-k})}{K_*(h_n)}
\nonumber\\
&=
\frac{M^{-(n-k)}/(1+(n-k)\log B)}{M^{-n}/(1+n\log B)}
\nonumber\\
&\asymp
M^k\,\frac{n+1}{n-k+1}.
\label{eq:crit-ratio-active}
\end{align}

From \eqref{eq:crit-desc}, \eqref{eq:crit-mua}, \eqref{eq:crit-An}, and \eqref{eq:crit-Delta-asymp},
\begin{align*}
\int_{S(J)}
\frac{K_*\bigl((1-|z|)/|J|\bigr)}{K_*(1-|z|)}\,d\mu_1(z)
&\asymp
\sum_{n=k}^\infty
\frac{A_n}{A_k}\cdot\frac{\Delta_n^{(1)}}{A_n}\cdot
M^k\,\frac{n+1}{n-k+1}
\\
&\asymp
\frac{\log(k+2)}{(k+1)^2}
\sum_{n=k}^\infty
\frac{1}{(n-k+1)\log^2(n+2)}.
\end{align*}
Split the infinite sum at $n=2k$:
\begin{align}
\sum_{n=k}^\infty
\frac{1}{(n-k+1)\log^2(n+2)}
&\le
\frac{1}{\log^2(k+2)}\sum_{r=1}^{k+1}\frac{1}{r}
+
\sum_{n=2k+1}^\infty\frac{2}{n\log^2(n+2)}
\nonumber\\
&\lesssim
\frac{1}{\log(k+2)}
+
\int_{2k+2}^\infty\frac{dt}{t\log^2 t}
\nonumber\\ &\lesssim
\frac{1}{\log(k+2)}.
\label{eq:crit-Sk}
\end{align}
Since $\log(2/|J|)=\log 2+k\log B\asymp k+1$,
\begin{equation}
\label{eq:crit-active-bound}
\sup_{k\ge n_0}\sup_{J\in\mathcal{F}_k}
\left(\log\frac{2}{|J|}\right)^2
\int_{S(J)}
\frac{K_*\bigl((1-|z|)/|J|\bigr)}{K_*(1-|z|)}\,d\mu_1(z)
<\infty.
\end{equation}

Now take an arbitrary arc $I\subset\mathbb{T}$.
If $h_{k+1}<|I|\le h_k$ with $k\ge n_0$ and $S(I)\cap\operatorname{supp}\mu_1\ne\varnothing$,
choose $J_1,\ldots,J_s\in\mathcal{F}_k$ as in Lemma~\ref{lem:crit-hull}.
The bound $1\le |J_\nu|/|I|<B$ implies $\log(2/|I|)\asymp\log(2/|J_\nu|)$.
Together with \eqref{eq:hull-ratio},
\begin{align*}
 & \left(\log\frac{2}{|I|}\right)^2
\int_{S(I)}
\frac{K_*\bigl((1-|z|)/|I|\bigr)}{K_*(1-|z|)}\,d\mu_1(z)
\\
&\lesssim
\sum_{\nu=1}^s
\left(\log\frac{2}{|J_\nu|}\right)^2
\int_{S(J_\nu)}
\frac{K_*\bigl((1-|z|)/|J_\nu|\bigr)}{K_*(1-|z|)}\,d\mu_1(z)\lesssim 1.
\end{align*}
If $|I|>h_{n_0}$ and $z\in S(I)$, then $1-|z|\le |I|$, so
\begin{align}
\frac{K_*\bigl((1-|z|)/|I|\bigr)}{K_*(1-|z|)}
&=
|I|^{-1/2}
\left(1+\frac{\log(1/|I|)}{1+\log\bigl(|I|/(1-|z|)\bigr)}\right)
\nonumber\\
&\le
h_{n_0}^{-1/2}\bigl(1+\log(1/h_{n_0})\bigr).
\label{eq:crit-large-arc}
\end{align}
Because $\mu_1(\mathbb{D})<\infty$ and $\log(2/|I|)\le\log(2/h_{n_0})$,
this establishes \eqref{eq:crit-test-finite} for $a=1$.

Next assume $a>1$. Since $T_m^{(a)}=(T_m^{(1)})^a$, apply the mean value theorem to the function $t\mapsto t^a$ on the interval $[T_{m+1}^{(1)},T_m^{(1)}]$.
For all $m\ge k\ge n_0$,
\[
\Delta_m^{(a)}
=
\bigl(T_m^{(1)}\bigr)^a-\bigl(T_{m+1}^{(1)}\bigr)^a
\le
a\bigl(T_m^{(1)}\bigr)^{a-1}\Delta_m^{(1)}
\le
a[\log(k+2)]^{1-a}\Delta_m^{(1)}.
\]
Suppose $h_{k+1}<|I|\le h_k$ with $k\ge n_0$.
Every atom in $S(I)$ belongs to generation $m\ge k$, so
\begin{align*}
&\left(\log\frac{2}{|I|}\right)^2
\int_{S(I)}
\frac{K_*\bigl((1-|z|)/|I|\bigr)}{K_*(1-|z|)}\,d\mu_a(z)
\\
\le&
a[\log(k+2)]^{1-a}
\left(\log\frac{2}{|I|}\right)^2
\int_{S(I)}
\frac{K_*\bigl((1-|z|)/|I|\bigr)}{K_*(1-|z|)}\,d\mu_1(z)
 \lesssim
[\log(k+2)]^{1-a}.
\end{align*}
Letting $k\to\infty$ gives \eqref{eq:crit-test-vanish}.
For arcs satisfying $|I|>h_{n_0}$, the estimate \eqref{eq:crit-large-arc} and finiteness of $\mu_a(\mathbb{D})$ supply a uniform bound.
This completes the proof of \eqref{eq:crit-test-finite} for all $a>1$.
\end{proof}

We now construct analytic test functions belonging to the space $Q_{K_*}$.
By \cite[Lemma~2.3]{HuLuoXiaoZhou2026}, for a sufficiently large integer $b$, the weighted Bergman projection
\[
B_b G(z)
=
(b+1)\int_{\mathbb{D}}
\frac{G(w)(1-|w|^2)^b}{(1-z\overline{w})^{b+2}}\,dA(w)
\]
is bounded on $T_{K_*}$.
The hypotheses (a)--(d) of that reference match our admissibility conditions, which we have verified for $K_*$.
Hence
\begin{equation}
\label{eq:crit-Bb-bound}
\|B_b G\|_{T_{K_*}}
\lesssim
\|G\|_{T_{K_*}}.
\end{equation}

For each $J\in\mathcal{F}$, let $T(J)$ denote the Whitney tile in our fixed dyadic grid.
Choose a Whitney rectangle $R_J\subset T(J)$ centered at $z_J$, with radial and tangential sides, and side lengths comparable to $\varepsilon|J|$.
The relative size is fixed uniformly over all $J$.
Set
\[
A_*(R_J)=\int_{R_J} K_*(1-|w|)\,dA(w)\asymp |J|^2 K_*(|J|),
\qquad
b_J=A_*(R_J)^{-1/2}\mathbf{1}_{R_J},
\]
and define
\begin{align*}
\psi_J(z)
&=
\int_0^z B_b b_J(\xi)\,d\xi
=
A_*(R_J)^{-1/2}
\int_{R_J}
\frac{(1-|w|^2)^b}{\overline{w}}
\left[\frac{1}{(1-z\overline{w})^{b+1}}-1\right]dA(w).
\end{align*}

\begin{lemma}
\label{lem:packet-pointwise}
Set $\eta_J=\overline{\zeta_J}\in\mathbb{T}$ and
\[
\Psi_n(z)=\sum_{J\in\mathcal{F}_n}\eta_J\psi_J(z),
\qquad n\ge n_0.
\]
Then the following two statements hold.
\begin{enumerate}
\item There exists a constant $c_0>0$ such that for every $H\in\mathcal{F}_m$ with $m>n\ge n_0$,
\begin{equation}
\label{eq:Psi-lower}
\operatorname{Re}\Psi_n(z_H)
\ge
\frac{c_0}{\sqrt{K_*(h_n)}};
\end{equation}

\item For every $0<r<1$ and $J\in\mathcal{F}_n$,
\begin{equation}
\label{eq:psi-compact}
\sup_{|z|\le r}|\psi_J(z)|
\lesssim
\frac{h_n^{b+1}}{\sqrt{K_*(h_n)}}.
\end{equation}
\end{enumerate}
\end{lemma}

\begin{proof}
(i) Fix $J\in\mathcal{F}_n$ and write $h=|J|=h_n$. For any $w\in R_J$, we have
\[
1-|w|\asymp h,
\qquad
\operatorname{Area}(R_J)\asymp h^2,
\qquad
A_*(R_J)^{1/2}\asymp h\sqrt{K_*(h)}.
\]
Take $H\in\mathcal{F}_m$ with $m>n$ and $H\subsetneq J$. The construction gives $1-|z_H|=\tau h_m\le h/B$, and \eqref{eq:crit-geom} yields $d_{\mathbb{T}}(\zeta_H,\zeta_J)\le \frac12\delta h$. For all $w\in R_J$, it follows that
\[
|1-z_H\overline{w}|\asymp h,
\qquad
|\arg(1-z_H\overline{w})|\le C(\delta+\varepsilon),
\qquad
\left|\arg\left(\frac{\eta_J}{\overline{w}}\right)\right|\le C\varepsilon h.
\]
We choose $\delta$ and $\varepsilon$ sufficiently small so that $(b+1)C(\delta+\varepsilon)<\pi/8$ and $C\varepsilon<\pi/8$. Here $C$ is an absolute geometric constant valid for small $\delta,\varepsilon$ and $B\ge 4$, so this choice depends only on the parameter $b$. Under these conditions,
\[
\operatorname{Re}\left[\frac{\eta_J}{\overline{w}(1-z_H\overline{w})^{b+1}}\right]
\gtrsim
h^{-b-1},
\qquad w\in R_J.
\]
Integrating over $R_J$, we obtain for all sufficiently large $n_0$ the lower bound
\[
\operatorname{Re}\bigl(\eta_J\psi_J(z_H)\bigr)
\ge
\frac{c_1}{\sqrt{K_*(h)}}
-
\frac{C_1 h^{b+1}}{\sqrt{K_*(h)}}
\ge
\frac{c_1}{2\sqrt{K_*(h)}}.
\]

We now estimate $\psi_J(z)$ for general $z\in\mathbb{D}\setminus\{0\}$. For $w\in R_J$, the elementary distance bound gives $|1-z\overline{w}|\gtrsim h+d_{\mathbb{T}}(z/|z|,\zeta_J)$. Substituting this into the integral representation of $\psi_J(z)$ leads to
\[
|\psi_J(z)|
\lesssim
\frac{1}{\sqrt{K_*(h)}}
\left(1+\frac{d_{\mathbb{T}}(z/|z|,\zeta_J)}{h}\right)^{-b-1}
+
\frac{h^{b+1}}{\sqrt{K_*(h)}}.
\]
Fix again $H\in\mathcal{F}_m$ with $m>n$, and let $J_n(H)\in\mathcal{F}_n$ denote its unique ancestor in $\mathcal{F}_n$. By \eqref{eq:crit-geom}, if we order the other arcs in both circular directions away from $J_n(H)$ up to the semicircle, the $\ell$-th arc in either direction lies at distance at least $G\ell h_n$ from the ancestor. In other words, only boundedly many arc centers can fall within each annulus of width $G h_n$. Combining contributions from both directions,
\[
\sqrt{K_*(h_n)}
\sum_{\substack{J\in\mathcal{F}_n\\J\ne J_n(H)}}|\psi_J(z_H)|
\le
C_2\sum_{\ell=1}^\infty (G\ell)^{-b-1}
+
C_2 A_n h_n^{b+1}.
\]
From \eqref{eq:crit-An} and the scaling $h_n=M^{-2n}$,
\[
A_n h_n^{b+1}
\lesssim
M^{-(2b+1)n}\,\frac{(n+1)^2}{\log(n+2)}
\to 0
\qquad\text{as }n\to\infty.
\]
The constants $c_1,C_1,C_2$ in these local estimates depend only on $b,\varepsilon,\delta,\tau$, and not on $G,M,n_0$. Following the order of assumptions, we first choose $G$ large enough so that $C_2\sum_{\ell=1}^\infty(G\ell)^{-b-1}\le c_1/8$. After $M$ is fixed, we increase $n_0$ if necessary to ensure the main packet estimate holds and $C_2 A_n h_n^{b+1}\le c_1/8$ for all $n\ge n_0$. Then
\begin{align*}
\operatorname{Re}\Psi_n(z_H)
&\ge
\operatorname{Re}\bigl(\eta_{J_n(H)}\psi_{J_n(H)}(z_H)\bigr)
-
\sum_{\substack{J\in\mathcal{F}_n\\J\ne J_n(H)}}|\psi_J(z_H)|
\ge
\frac{c_1}{4\sqrt{K_*(h_n)}},
\end{align*}
which establishes \eqref{eq:Psi-lower} with $c_0=c_1/4$.

(ii) Suppose $|z|\le r<1$. For $w\in R_J$, we have $|1-z\overline{w}|\ge 1-r$. This uniform bound gives
\[
|\psi_J(z)|
\lesssim
\frac{1}{h_n\sqrt{K_*(h_n)}}
\int_{R_J} (1-|w|^2)^b\,dA(w)
\asymp
\frac{h_n^{b+1}}{\sqrt{K_*(h_n)}},
\]
and this completes the proof of \eqref{eq:psi-compact}.
\end{proof}

To control the $Q_{K_*}$ norms of linear combinations of the functions $\psi_J$, we invoke the following norm estimate, which is adapted from \cite[Lemma~2.6]{HuLuoXiaoZhou2026}.

\begin{lemma}
\label{lem:packet-TK}
Let $\mathcal{A}\subset\mathcal{F}$ be a finite collection and let $\{d_J\}_{J\in\mathcal{A}}$ be a family of nonnegative numbers satisfying
\begin{equation}
\label{eq:packet-coeff-cond}
\sup_{E\in\mathcal{D}}
\sum_{\substack{J\in\mathcal{A}\\J\subset E}}
\frac{K_*(|J|/|E|)}{K_*(|J|)}\,d_J
\le \Lambda.
\end{equation}
Then for any choice of phases $\omega_J\in\mathbb{T}$, the function $G=\sum_{J\in\mathcal{A}}\omega_J\sqrt{d_J}\,b_J$ satisfies $\|G\|_{T_{K_*}}^2\lesssim\Lambda$.
\end{lemma}

\begin{proof}
Since $B>2$, the sets $R_J\subset T(J)$ for $J\in\mathcal{A}$ are pairwise disjoint. Fix an arc $I\subset\mathbb{T}$. On each $R_J$, we have $1-|w|\le |J|$, $\operatorname{Area}(R_J)\asymp |J|^2$, and $A_*(R_J)\asymp |J|^2 K_*(|J|)$. By monotonicity of $K_*$,
\begin{align*}
\int_{S(I)} |G(w)|^2 K_*\!\left(\frac{1-|w|}{|I|}\right)dA(w)
&=
\sum_{\substack{J\in\mathcal{A}\\R_J\cap S(I)\ne\varnothing}}
\frac{d_J}{A_*(R_J)}
\int_{R_J\cap S(I)} K_*\!\left(\frac{1-|w|}{|I|}\right)dA(w)
\\
&\lesssim
\sum_{\substack{J\in\mathcal{A}\\T(J)\cap S(I)\ne\varnothing}}
\frac{K_*(|J|/|I|)}{K_*(|J|)}\,d_J.
\end{align*}
We separate the sum into the cases $J\subset I$ and $J\not\subset I$.

First assume $J\subset I$. Let $\mathcal{M}(I)$ denote the family of maximal dyadic subarcs of $I$. Every $J\in\mathcal{A}$ contained in $I$ belongs to a unique $H\in\mathcal{M}(I)$. For each $j\ge 0$, there are at most boundedly many $H\in\mathcal{M}(I)$ such that $2^{-j-1}|I|<|H|\le 2^{-j}|I|$. Using the relation $\phi_{K_*}(s)=s^{1/2}$ for $0<s\le 1$ together with condition \eqref{eq:packet-coeff-cond},
\begin{align*}
\sum_{\substack{J\in\mathcal{A}\\J\subset I}}
\frac{K_*(|J|/|I|)}{K_*(|J|)}\,d_J
&\le
\sum_{H\in\mathcal{M}(I)}
\phi_{K_*}\!\left(\frac{|H|}{|I|}\right)
\sum_{\substack{J\in\mathcal{A}\\J\subset H}}
\frac{K_*(|J|/|H|)}{K_*(|J|)}\,d_J
\\
&\le
\Lambda\sum_{H\in\mathcal{M}(I)}\left(\frac{|H|}{|I|}\right)^{1/2}
\lesssim
\Lambda\sum_{j=0}^\infty 2^{-j/2}
\lesssim\Lambda.
\end{align*}

Next consider those $J\not\subset I$ for which $T(J)\cap S(I)\ne\varnothing$. Choose a point $w\in T(J)\cap S(I)$. Then
\[
\frac{|J|}{2}<1-|w|\le |I|
\implies
|J|\le 2|I|.
\]
Moreover, $w/|w|\in J\cap I$ and $J\not\subset I$ force $J$ to contain an endpoint of $I$. Consequently, for each $j\ge -1$, there are at most boundedly many such arcs $J$ satisfying $2^{-j-1}|I|<|J|\le 2^{-j}|I|$. Taking $E=J$ in \eqref{eq:packet-coeff-cond} and recalling $K_*(1)=1$, we obtain $d_J\le\Lambda K_*(|J|)$. Therefore,
\begin{align*}
\sum_{\substack{J\in\mathcal{A},\,J\not\subset I\\T(J)\cap S(I)\ne\varnothing}}
\frac{K_*(|J|/|I|)}{K_*(|J|)}\,d_J
&\le
\Lambda
\sum_{\substack{J\in\mathcal{A},\,J\not\subset I\\T(J)\cap S(I)\ne\varnothing}}
K_*\!\left(\frac{|J|}{|I|}\right)
\\
&\lesssim
\Lambda\left(1+\sum_{j=1}^\infty K_*(2^{-j})\right)
\le
\Lambda\left(1+\sum_{j=1}^\infty 2^{-j/2}\right)
\lesssim\Lambda.
\end{align*}
Combining the two estimates and taking the supremum over all arcs $I\subset\mathbb{T}$ yields $\|G\|_{T_{K_*}}^2\lesssim\Lambda$.
\end{proof}

\begin{lemma}
\label{lem:active-to-dyadic}
Let $\mathcal{A}\subset\mathcal{F}$ be a finite set and let $\{d_J\}_{J\in\mathcal{A}}$ be nonnegative numbers. If
\[
\sup_{k\ge n_0}\sup_{E\in\mathcal{F}_k}
\sum_{\substack{J\in\mathcal{A}\\J\subset E}}
\frac{K_*(|J|/|E|)}{K_*(|J|)}\,d_J
\le \Lambda,
\]
then inequality \eqref{eq:packet-coeff-cond} holds with $\Lambda$ replaced by $C\Lambda$, where $C>0$ depends only on $B$ and $n_0$.
\end{lemma}

\begin{proof}
Fix an arbitrary $E\in\mathcal{D}$. We treat two size regimes separately.

First suppose $|E|>h_{n_0}$. Each $J\in\mathcal{A}$ has a unique ancestor $H\in\mathcal{F}_{n_0}$ satisfying $|H|=h_{n_0}<|E|$. Since $|J|/|E|<|J|/|H|$ and $K_*$ is monotone,
\[
K_*\!\left(\frac{|J|}{|E|}\right)
\le
K_*\!\left(\frac{|J|}{|H|}\right).
\]
Summing over all $H\in\mathcal{F}_{n_0}$,
\begin{align*}
\sum_{\substack{J\in\mathcal{A}\\J\subset E}}
\frac{K_*(|J|/|E|)}{K_*(|J|)}\,d_J
&\le
\sum_{H\in\mathcal{F}_{n_0}}
\sum_{\substack{J\in\mathcal{A}\\J\subset H}}
\frac{K_*(|J|/|H|)}{K_*(|J|)}\,d_J
\le
A_{n_0}\Lambda.
\end{align*}

Now suppose $|E|\le h_{n_0}$. Choose $k\ge n_0$ such that $h_{k+1}<|E|\le h_k$. Any $J\in\mathcal{A}$ contained in $E$ satisfies $|J|\le |E|\le h_k$, so $J$ has a unique ancestor $H_\nu\in\mathcal{F}_k$ intersecting $E$. As in Lemma~\ref{lem:crit-hull}, condition \eqref{eq:crit-geom} guarantees that there are at most $s\le 2$ such arcs $H_1,\dots,H_s\in\mathcal{F}_k$.

For each $H_\nu$ and each $J\subset E\cap H_\nu$, set $r=|H_\nu|/|E|\in[1,B)$ and $x=|J|/|H_\nu|$. Then $rx=|J|/|E|\le 1$, and the estimate established in the proof of Lemma~\ref{lem:crit-hull} gives
\[
K_*\!\left(\frac{|J|}{|E|}\right)
=
K_*(rx)
\le
\sqrt{B}\,(1+\log B)\,K_*\!\left(\frac{|J|}{|H_\nu|}\right).
\]
Hence
\begin{align*}
\sum_{\substack{J\in\mathcal{A}\\J\subset E}}
\frac{K_*(|J|/|E|)}{K_*(|J|)}\,d_J
&\le
\sqrt{B}\,(1+\log B)
\sum_{\nu=1}^s
\sum_{\substack{J\in\mathcal{A}\\J\subset H_\nu}}
\frac{K_*(|J|/|H_\nu|)}{K_*(|J|)}\,d_J
\le
2\sqrt{B}\,(1+\log B)\Lambda.
\end{align*}
Putting both cases together, the lemma holds with constant $C=\max\{A_{n_0},\,2\sqrt{B}\,(1+\log B)\}$.
\end{proof}

We now complete the proof of Theorem~\ref{thm:main-critical} by taking $\mu=\mu_{3/2}$ and $\nu=\mu_2$.

\begin{proof}[Proof of Theorem~\ref{thm:main-critical}]
By Proposition~\ref{prop:crit-testing}, both measures $\mu_{3/2}$ and $\mu_2$ satisfy the conditions \eqref{eq:intro-Kstar-test} and \eqref{eq:intro-Kstar-vanish}. The argument proceeds in three steps.

\medskip
We first establish that $J_{\mu_{3/2}}$ is unbounded. Fix an integer $N>n_0$ and define
\[
\Lambda_N = 1 + \log\log(N+3).
\]
For each $J\in\mathcal{F}_n$ with $n_0\le n\le N$, set
\[
d_J^{(N)} = \frac{K_*(h_n)}{(n+1)^2\Lambda_N}.
\]
Define the functions
\[
G_N = \sum_{n=n_0}^N \sum_{J\in\mathcal{F}_n} \eta_J \sqrt{d_J^{(N)}}\, b_J
\qquad\text{and}\qquad
F_N(z) = \int_0^z B_b G_N(\xi)\,d\xi.
\]

Take any $E\in\mathcal{F}_k$ with $n_0\le k\le N$. Using \eqref{eq:crit-desc}, \eqref{eq:crit-An}, and the estimate
\[
K_*\!\left(\frac{h_n}{h_k}\right)
\lesssim
\frac{M^{-(n-k)}}{n-k+1}
\qquad (n\ge k),
\]
we compute
\begin{align*}
\sum_{\substack{J\subset E\\n_0\le n(J)\le N}}
\frac{K_*(|J|/|E|)}{K_*(|J|)}\,d_J^{(N)}
&=
\frac{1}{\Lambda_N}
\sum_{n=k}^N \frac{A_n}{A_k}\cdot\frac{K_*(h_n/h_k)}{(n+1)^2}
\\
&\lesssim
\frac{\log(k+2)}{(k+1)^2\Lambda_N}
\sum_{n=k}^N \frac{1}{(n-k+1)\log(n+2)}.
\end{align*}

Let $r=n-k+1$ and split the sum at $n=2k$. When $k\le n\le 2k$, we have $\log(n+2)\ge\log(k+2)$. When $n\ge 2k+1$, we have $n+2=r+k+1\ge r+1$. Therefore
\begin{align*}
\sum_{n=k}^N \frac{1}{(n-k+1)\log(n+2)}
&\le
\frac{1}{\log(k+2)}\sum_{r=1}^{k+1}\frac{1}{r}
+
\sum_{r=1}^{N+1}\frac{1}{r\log(r+1)}
\lesssim
1+\log\log(N+3)
=
\Lambda_N.
\end{align*}
Since $\log(k+2)/(k+1)^2\le 1$, we obtain
\[
\sup_{n_0\le k\le N}\sup_{E\in\mathcal{F}_k}
\sum_{\substack{J\subset E\\n_0\le n(J)\le N}}
\frac{K_*(|J|/|E|)}{K_*(|J|)}\,d_J^{(N)}
\lesssim 1.
\]
Because $F_N(0)=0$ and $F_N'=B_b G_N$, Lemmas~\ref{lem:packet-TK} and \ref{lem:active-to-dyadic}, together with \eqref{eq:crit-Bb-bound} and \eqref{eq:QK-equiv}, imply $\sup_{N>n_0}\|F_N\|_{Q_{K_*}}<\infty$.

On the other hand, fix $H\in\mathcal{F}_m$ with $m\ge N+1$. By Lemma~\ref{lem:packet-pointwise}\textup{(i)}, for all sufficiently large $N$,
\begin{align*}
\operatorname{Re} F_N(z_H)
&=
\sum_{n=n_0}^N \frac{\sqrt{K_*(h_n)}}{(n+1)\sqrt{\Lambda_N}}\,\operatorname{Re}\Psi_n(z_H)
\\
&\ge
\frac{c_0}{\sqrt{\Lambda_N}}\sum_{n=n_0}^N \frac{1}{n+1}
\gtrsim
\frac{\log N}{\sqrt{\log\log N}}.
\end{align*}
Recall that the total $\mu_{3/2}$ mass over generations $m\ge N+1$ satisfies $T_{N+1}^{(3/2)}\asymp(\log N)^{-3/2}$. Applying \eqref{eq:tent-L2},
\begin{align*}
\|F_N\|_{T_{K_*}^\infty(\mu_{3/2})}^2
&\ge
\int_{\mathbb{D}} |F_N(z)|^2\,d\mu_{3/2}(z)
\\
&\ge
\sum_{m=N+1}^\infty \sum_{H\in\mathcal{F}_m} \mu_{3/2}(\{z_H\})\,|F_N(z_H)|^2
\\
&\gtrsim
\frac{(\log N)^2}{\log\log N}\,T_{N+1}^{(3/2)}
\asymp
\frac{\sqrt{\log N}}{\log\log N}
\to\infty
\qquad (N\to\infty).
\end{align*}
This shows that $J_{\mu_{3/2}}:Q_{K_*}\to T_{K_*}^\infty(\mu_{3/2})$ is unbounded.

\medskip
We next prove the boundedness of $J_{\mu_2}$. Let $f\in Q_{K_*}$ and take $E\in\mathcal{F}_k$ with $k\ge n_0$. For each $J\in\mathcal{F}$ with $J\subsetneq E$, let $P(J)$ denote its parent in $\mathcal{F}$ and set
\[
x_J = f(z_J) - f(z_{P(J)}).
\]
For any $H\in\mathcal{F}_m$ with $H\subseteq E$ and $m\ge k$, the telescoping identity
\[
f(z_H) - f(z_E)
=
\sum_{\substack{H\subseteq J\subsetneq E\\J\in\mathcal{F}}} x_J
\]
holds. By the Cauchy--Schwarz inequality and the bound $\sum_{j=k+1}^m (j+1)^{-1}\le\log(m+2)$,
\begin{align*}
|f(z_H)-f(z_E)|^2
&\le
\left(\sum_{j=k+1}^m \frac{1}{j+1}\right)
\left(\sum_{\substack{H\subseteq J\subsetneq E\\J\in\mathcal{F}}} (n(J)+1)|x_J|^2\right)
\\
&\le
\log(m+2)
\sum_{\substack{H\subseteq J\subsetneq E\\J\in\mathcal{F}}} (n(J)+1)|x_J|^2.
\end{align*}

Using \eqref{eq:crit-ratio-active}, \eqref{eq:crit-Delta-asymp} with $a=2$, \eqref{eq:crit-desc}, and Tonelli's theorem--noting that each $J\in\mathcal{F}_j$ has $A_m/A_j$ descendants in $\mathcal{F}_m$--we obtain
\begin{align*}
&\int_{S(E)} |f(z)-f(z_E)|^2\,
\frac{K_*\bigl((1-|z|)/|E|\bigr)}{K_*(1-|z|)}\,d\mu_2(z)
\\
&\qquad\lesssim
\sum_{m=k+1}^\infty
\frac{M^k(m+1)}{m-k+1}\cdot\frac{\Delta_m^{(2)}}{A_m}
\sum_{\substack{H\in\mathcal{F}_m\\H\subset E}}
\log(m+2)
\sum_{\substack{H\subseteq J\subsetneq E\\J\in\mathcal{F}}}
(n(J)+1)|x_J|^2
\\
&\qquad\asymp
\sum_{j=k+1}^\infty
\frac{M^k(j+1)}{A_j}
\sum_{\substack{J\in\mathcal{F}_j\\J\subset E}} |x_J|^2
\sum_{m=j}^\infty
\frac{1}{(m-k+1)\log^2(m+2)}.
\end{align*}
Since $m-k+1\ge m-j+1$, the estimate \eqref{eq:crit-Sk} gives
\[
\sum_{m=j}^\infty \frac{1}{(m-k+1)\log^2(m+2)}
\le
\sum_{m=j}^\infty \frac{1}{(m-j+1)\log^2(m+2)}
\lesssim
\frac{1}{\log(j+2)}.
\]
Combining this with \eqref{eq:crit-An} and \eqref{eq:crit-Khn},
\begin{align*}
\frac{M^k(j+1)}{A_j\log(j+2)}
&\asymp
\frac{M^{-(j-k)}}{j+1}
\lesssim
\frac{M^{-(j-k)}}{1+(j-k)\log B}\\
&=
K_*\!\left(\frac{h_j}{h_k}\right)
=
K_*\!\left(\frac{|J|}{|E|}\right).
\end{align*}

We now work on the dyadic tree $\mathcal{D}(E)$ with centers $z_D=(1-\frac34|D|)\zeta_D$, as introduced in Section~\ref{sec:subcritical}. For each $J\in\mathcal{F}$ with $J\subsetneq E$, the dyadic chain from $P(J)$ to $J$ contains $\log_2 B$ steps. Lemma~\ref{lem:whitney-osc} therefore yields
\[
|x_J|^2
\lesssim
\sum_{\substack{D\in\mathcal{D}(E)\\J\subseteq D\subsetneq P(J)}}
\int_{\widetilde{T}(D)} |f'(\zeta)|^2\,dA(\zeta).
\]
Each $D$ lies in at most $B$ such chains, since $h_j\le |D|<h_{j-1}$ determines the generation $j$ of $J$ and $D$ contains at most $B$ arcs of length $h_j$. As $K_*$ is nondecreasing, $K_*(|J|/|E|)\le K_*(|D|/|E|)$. Lemma~\ref{lem:qk-energy} now gives
\begin{align*}
\int_{S(E)} |f(z)-f(z_E)|^2\,
\frac{K_*\bigl((1-|z|)/|E|\bigr)}{K_*(1-|z|)}\,d\mu_2(z)
&\lesssim
\sum_{D\in\mathcal{D}(E)}
K_*\!\left(\frac{|D|}{|E|}\right)
\int_{\widetilde{T}(D)} |f'(\zeta)|^2\,dA(\zeta)
\\
&\lesssim
\|f\|_{Q_{K_*},*}^2.
\end{align*}

Lemma~\ref{lem:QK-growth} provides the pointwise bound $|f(z_E)|\lesssim \|f\|_{Q_{K_*}}\log(2/|E|)$. Using the elementary inequality $|f(z)|^2\le 2|f(z)-f(z_E)|^2+2|f(z_E)|^2$, together with Proposition~\ref{prop:crit-testing}, we arrive at
\begin{equation}
\label{eq:mu2-active-bound}
\begin{aligned}
&\int_{S(E)} |f(z)|^2\,
  \frac{K_*\bigl((1-|z|)/|E|\bigr)}{K_*(1-|z|)}\,d\mu_2(z)
\\
&\quad\lesssim
  \|f\|_{Q_{K_*},*}^2
  +\|f\|_{Q_{K_*}}^2
  \left(\log\frac{2}{|E|}\right)^2
  \int_{S(E)}
  \frac{K_*\bigl((1-|z|)/|E|\bigr)}{K_*(1-|z|)}\,d\mu_2(z)
\\
&\quad\lesssim
  \|f\|_{Q_{K_*}}^2,
\end{aligned}
\end{equation}
uniformly over all $E\in\mathcal{F}_k$ with $k\ge n_0$.

Let $I\subseteq\mathbb{T}$ be an arbitrary arc.
If $|I|\le h_{n_0}$, Lemma~\ref{lem:crit-hull} together with estimate \eqref{eq:mu2-active-bound} immediately controls the integral over $S(I)$ by $O(\|f\|_{Q_{K_*}}^2)$.
If instead $|I|>h_{n_0}$, then \eqref{eq:crit-large-arc} provides a uniform bound for the weight ratio on $S(I)$.
Recall that every atom of $\mu_2$ belongs to one of the finitely many sets $S(E)$ with $E\in\mathcal{F}_{n_0}$, and on each such set the inequality
\[
\frac{K_*\bigl((1-|z|)/|E|\bigr)}{K_*(1-|z|)}\ge 1
\]
holds.
Applying \eqref{eq:mu2-active-bound}, we compute
\begin{align*}
\int_{S(I)} |f(z)|^2\,
\frac{K_*\bigl((1-|z|)/|I|\bigr)}{K_*(1-|z|)}\,d\mu_2(z)
&\lesssim
\int_{\mathbb{D}} |f(z)|^2\,d\mu_2(z)
\\
&\le
\sum_{E\in\mathcal{F}_{n_0}}
\int_{S(E)} |f(z)|^2\,
\frac{K_*\bigl((1-|z|)/|E|\bigr)}{K_*(1-|z|)}\,d\mu_2(z)
\\
&\lesssim
\|f\|_{Q_{K_*}}^2.
\end{align*}
This shows that the embedding operator $J_{\mu_2}:Q_{K_*}\to T_{K_*}^\infty(\mu_2)$ is bounded.

\medskip

We next verify that $J_{\mu_2}$ fails to be compact.
For each sufficiently large integer $N$ satisfying $s_N=\lceil\sqrt{N}\rceil\ge n_0$, define
\[
U_N(z)
=
\sum_{n=s_N}^N \frac{\sqrt{K_*(h_n)}}{n+1}\,\Psi_n(z).
\]
One has $U_N(0)=0$, and the derivative may be written as $U_N'=B_b H_N$, where
\[
H_N = \sum_{n=s_N}^N \sum_{J\in\mathcal{F}_n} \eta_J \sqrt{d_J}\, b_J,
\qquad
d_J = \frac{K_*(h_n)}{(n+1)^2}.
\]
Take any $E\in\mathcal{F}_k$ with $n_0\le k\le N$.
For all $n\ge s_N$, the inequality $\log(n+2)\ge\log(s_N+2)$ holds, and
\[
\sum_{n=\max\{k,s_N\}}^N (n-k+1)^{-1}
\le
\sum_{r=1}^{N+1} r^{-1}
\le
1+\log(N+1).
\]
It follows that
\begin{align*}
\sum_{\substack{J\subset E\\s_N\le n(J)\le N}}
\frac{K_*(|J|/|E|)}{K_*(|J|)}\,d_J
&\lesssim
\frac{\log(k+2)}{(k+1)^2}
\sum_{n=\max\{k,s_N\}}^N \frac{1}{(n-k+1)\log(n+2)}
\\
&\le
\frac{\log(k+2)}{(k+1)^2}\cdot\frac{1+\log(N+1)}{\log(s_N+2)}
\lesssim 1,
\end{align*}
uniformly in $k$ and $N$.
The uniformity comes from the equivalence $\log(s_N+2)\asymp\log(N+1)$.
Lemmas~\ref{lem:active-to-dyadic} and \ref{lem:packet-TK} therefore give
$\sup_N\|H_N\|_{T_{K_*}}<\infty$.
By \eqref{eq:crit-Bb-bound} and \eqref{eq:QK-equiv}, it follows that
\[
\sup_N \|U_N\|_{Q_{K_*}}<\infty.
\]

Now fix $0<r<1$.
By Lemma~\ref{lem:packet-pointwise}\textup{(ii)}, the factor $\sqrt{K_*(h_n)}$ cancels inside each summand, yielding
\begin{align*}
\sup_{|z|\le r}|U_N(z)|
&\le
\sum_{n=s_N}^N \frac{\sqrt{K_*(h_n)}}{n+1}
\sum_{J\in\mathcal{F}_n} \sup_{|z|\le r}|\psi_J(z)|
\\
&\lesssim
\sum_{n=s_N}^\infty \frac{A_n h_n^{b+1}}{n+1}
\to 0
\qquad (N\to\infty).
\end{align*}
The series converges because $A_n h_n^{b+1}\lesssim (n+1)^2(M B^{-(b+1)})^n$ and $b$ is chosen sufficiently large.
Therefore, $U_N\to 0$ uniformly on every compact subset of $\mathbb{D}$.

Finally, consider any $H\in\mathcal{F}_m$ with $m\ge N+1$.
Lemma~\ref{lem:packet-pointwise}\textup{(i)} gives
\begin{equation}
\label{eq:crit-UN-lower}
\operatorname{Re} U_N(z_H)
\ge
c_0\sum_{n=s_N}^N \frac{1}{n+1}
\gtrsim
\log\frac{N+1}{s_N}
\asymp
\log N.
\end{equation}
Using \eqref{eq:tent-L2} and the relation $T_{N+1}^{(2)}\asymp(\log N)^{-2}$, we get
\begin{align*}
\|J_{\mu_2} U_N\|_{T_{K_*}^\infty(\mu_2)}^2
&\ge \int_{\mathbb{D}} |U_N(z)|^2\,d\mu_2(z)\\
&\ge \sum_{m=N+1}^\infty \sum_{H\in\mathcal{F}_m}
      \mu_2(\{z_H\})\,|U_N(z_H)|^2\\
&\gtrsim (\log N)^2\,T_{N+1}^{(2)}\asymp 1
\end{align*}
for all sufficiently large $N$.
Lemma~\ref{lem:compact-criterion} then implies that $J_{\mu_2}$ is not compact.
\end{proof}

\begin{corollary}
\label{cor:little-o}
There exist an admissible weight $K$ and a finite positive atomic measure
$\mu$ on $\mathbb D$ such that
\[
\frac{\phi_K(s)}{K(s)}
=o\!\left(\log\frac{e}{s}\right)
\qquad (s\to0^+)
\]
and both \eqref{eq:main-bounded} and \eqref{eq:main-compact} hold,
yet $J_\mu\colon Q_K\to T_K^\infty(\mu)$ is unbounded.
\end{corollary}

\begin{proof}
For $0<t\le1$, set
\[
K_{\#}(t)=K_*(t)\bigl[\log(e+\log(1/t))\bigr]^{1/4},
\]
and put $K_{\#}(0)=0$ and $K_{\#}(t)=1$ for $t>1$.
Since $u\mapsto [\log(e+u)]^{1/4}/(1+u)$ is decreasing on $[0,\infty)$,
the function $t\mapsto K_{\#}(t)/\sqrt t$ is nondecreasing on $(0,1]$.
For each fixed $0<s\le1$, the ratio $K_{\#}(st)/K_{\#}(t)$ is at most
$\sqrt s$ for $0<t\le1$ and tends to $\sqrt s$ as $t\to0^+$. Hence
\[
\phi_{K_{\#}}(s)=\sqrt s,\qquad
\frac{\phi_{K_{\#}}(s)}{K_{\#}(s)}
=\frac{\log(e/s)}{[\log(e+\log(1/s))]^{1/4}},
\qquad 0<s\le1.
\]
This quotient is $o(\log(e/s))$ as $s\to0^+$, but it grows faster than
$(\log(e/s))^\theta$ for every fixed $\theta<1$.
Since $K_{\#}/K_*$ is nonincreasing on
$(0,\infty)$, we also have
\[
\frac{K_{\#}(st)}{K_{\#}(t)}
\le \frac{K_*(st)}{K_*(t)},\qquad s\ge1,\quad 0<t\le1.
\]
Thus $\phi_{K_{\#}}(s)\le\phi_{K_*}(s)=\sqrt{s}(1+\log s)$ for $s\ge1$.
These estimates give \eqref{eq:admissible-phi} with $\sigma=1$ and,
by taking $s=2$, the doubling condition \eqref{eq:K-doubling}.
Since $K_{\#}$ is continuous, nondecreasing and bounded, it is admissible.

In the construction of Theorem~\ref{thm:main-critical}, first choose $b$
so large that $B_b$ is bounded on both $T_{K_*}$ and $T_{K_{\#}}$,
as guaranteed by \cite[Lemma~2.3]{HuLuoXiaoZhou2026}.
Take $\mu=\mu_{3/2}$ in \eqref{eq:crit-mua}.
Applying the preceding ratio inequality with $s=1/|I|$ and $t=1-|z|$
for $z\in S(I)$, we obtain \eqref{eq:main-bounded} and
\eqref{eq:main-compact} for $K_{\#}$ from Proposition~\ref{prop:crit-testing}.

Use the functions $U_N$ and $H_N$ from the proof of
Theorem~\ref{thm:main-critical}. If $w\in S(I)$ and $H_N(w)\ne0$, then
$w\in R_J\subset T(J)$ for some $J\in\mathcal F_n$ with $n\le N$.
Since $1-|w|\ge h_n/2\ge B^{-N}/2$, the number
$x=(1-|w|)/|I|$ lies in $[B^{-N}/2,1]$. Consequently,
\[
\frac{K_{\#}(x)}{K_*(x)}
\le [\log(e+N\log B+\log 2)]^{1/4}
\lesssim (\log N)^{1/4}.
\]
Since $U_N(0)=0$ and $U_N'=B_bH_N$, the norm equivalence
\eqref{eq:QK-equiv} and the projection estimate for $K_{\#}$ give
\[
\|U_N\|_{Q_{K_{\#}}}^2
\lesssim \|H_N\|_{T_{K_{\#}}}^2
\lesssim (\log N)^{1/4}\|H_N\|_{T_{K_*}}^2
\lesssim (\log N)^{1/4}.
\]
The atoms of generations $m>N$ have total mass $T_{N+1}^{(3/2)}$.
By \eqref{eq:tent-L2} and \eqref{eq:crit-UN-lower},
\[
\|J_\mu U_N\|_{T_{K_{\#}}^\infty(\mu)}^2
\ge \int_{\mathbb D}|U_N|^2\,d\mu
\gtrsim (\log N)^2 T_{N+1}^{(3/2)}
\asymp (\log N)^{1/2}.
\]
It follows that $(\log N)^{-1/8}U_N$ is bounded in $Q_{K_{\#}}$
while its tent norm tends to infinity.
\end{proof}

\begin{remark}
The existence of a finite measure satisfying the vanishing logarithmic condition while admitting an unbounded embedding, as stated in part~\textup{(i)} of Theorem~\ref{thm:main-critical}, may also be deduced from \cite[Proposition~5.9]{CaoJiangLi2026}.
That result provides functions $g\in H^\infty\cap Q_{K_*}^{\log}$ and $f\in Q_{K_*}$ such that
\[
\int_{\mathbb{D}} |f(z)|^2 |g'(z)|^2 K_*(1-|z|^2)\,dA(z) = \infty.
\]
Set $d\sigma(z) = |g'(z)|^2 K_*(1-|z|)\,dA(z)$.
Since $g\in Q_{K_*}^{\log}$, the measure $\sigma$ satisfies condition \eqref{eq:intro-Kstar-test}, and $\int_{\mathbb{D}} |f|^2\,d\sigma = \infty$.
Choose radii $0=r_0<r_1<r_2<\cdots<1$ and $\lim_{n\to\infty}r_n=1$ so that the annuli
\[
A_k=\{z\in\mathbb{D}: r_{k-1}\le |z|<r_k\}
\]
satisfy
\[
\int_{A_k} |f(z)|^2\,d\sigma(z) \ge 1
\qquad (k\ge 1).
\]
Define $w(z)=1/k$ for $z\in A_k$, and let $d\widetilde{\sigma}(z)=w(z)\,d\sigma(z)$.
Then
\[
\int_{\mathbb{D}} |f(z)|^2\,d\widetilde{\sigma}(z)
=
\sum_{k=1}^\infty \frac{1}{k}\int_{A_k} |f(z)|^2\,d\sigma(z)
\ge
\sum_{k=1}^\infty \frac{1}{k}
= \infty.
\]
Because $\sup_{z\in S(I)} w(z)\to 0$ as $|I|\to 0$, we also have
\begin{align*}
&\left(\log\frac{2}{|I|}\right)^2
\int_{S(I)} \frac{K_*\bigl((1-|z|)/|I|\bigr)}{K_*(1-|z|)}\,d\widetilde{\sigma}(z)
\\
&\qquad\le
\left(\sup_{z\in S(I)} w(z)\right)
\left(\log\frac{2}{|I|}\right)^2
\int_{S(I)} \frac{K_*\bigl((1-|z|)/|I|\bigr)}{K_*(1-|z|)}\,d\sigma(z)
\to 0
\end{align*}
as $|I|\to 0$.
Hence $\widetilde{\sigma}$ satisfies \eqref{eq:intro-Kstar-vanish}.

On each dyadic Whitney box $T(D)$ with $D\in\mathcal{D}$, select a point $w_D\in\overline{T(D)}$ at which $|f(w_D)|=\max_{\overline{T(D)}}|f|$.
Define the atomic measure
\[
\sigma_{\mathrm{at}}
=
\sum_{D\in\mathcal{D}} \widetilde{\sigma}(T(D))\,\delta_{w_D}.
\]
This measure is finite, and
\[
\int_{\mathbb{D}} |f|^2\,d\sigma_{\mathrm{at}}
\ge
\int_{\mathbb{D}} |f|^2\,d\widetilde{\sigma}
= \infty.
\]
To verify its testing properties, fix an arc $I$ and let $I^*$ denote its concentric enlargement with length $\min\{8|I|,1\}$.
If $w_D\in S(I)$, then $|D|/2\le 1-|w_D|\le |D|$ and $|D|\le 2|I|$, which forces $T(D)\subset S(I^*)$.
For $z\in T(D)$, one has $1-|z|\asymp 1-|w_D|$ and $|I^*|\asymp |I|$ with constants independent of $D$ and $I$.
The controlled dilation behaviour of $K_*$ yields
\[
\frac{K_*((1-|w_D|)/|I|)}{K_*(1-|w_D|)}
\lesssim
\frac{K_*((1-|z|)/|I^*|)}{K_*(1-|z|)} .
\]
Using the pairwise disjointness of the Whitney boxes, we obtain
\[
\Lambda_{K_*,\sigma_{\mathrm{at}}}(I)
\lesssim
\Lambda_{K_*,\widetilde{\sigma}}(I^*),
\]
where $\Lambda_{K,\lambda}$ stands for the logarithmic testing quantity defined in the abstract.
This establishes both finiteness and the vanishing property for the atomic testing expression.

In contrast, the direct tree construction used in the main argument gives quantitative lower bounds for the tent norms and realises both parts~\textup{(i)} and \textup{(ii)} on the same support $\{z_H : H\in\mathcal{F}\}$, merely by adjusting the generation masses $\Delta_n^{(a)}$.
\end{remark}

\section*{Declarations}

\noindent\textbf{Funding.} This work was supported by the National
Natural Science Foundation of China (Grant No.~12371131) and (Grant No.~12401091).

\medskip

\noindent\textbf{Conflict of interest.} The authors declare no
competing interests.

\medskip

\noindent\textbf{Data availability.} Data sharing is not applicable
for this article as no datasets were generated or analyzed during the
current study.

\medskip

\noindent\textbf{Use of Generative-AI tools declaration.} During the
preparation and revision of this work, the authors used a generative-AI
tool for language editing, \LaTeX{} formatting, and assistance in checking
and clarifying mathematical arguments. The authors take full
responsibility for the content of the paper.

\end{document}